\documentclass[11pt,reqno]{article}
\usepackage{amsmath,amsfonts,amsthm,color,amssymb, mathrsfs}
\usepackage[makeroom]{cancel}
\usepackage{soul}
\usepackage{pxfonts}
\usepackage{extarrows}
\usepackage{authblk}
\usepackage{verbatim}

\allowdisplaybreaks[3]

\usepackage{xcolor}
\usepackage[T1]{fontenc}
\usepackage{wasysym}
\usepackage[normalem]{ulem}
\usepackage{stmaryrd} 

\usepackage[left=1in, right=1in, top=1.1in,bottom=1.1in]{geometry}
\usepackage{enumitem}
\usepackage{hyperref}
\hypersetup{
	colorlinks   = true,
	citecolor    = blue,
	linkcolor=blue
}
\allowdisplaybreaks
\usepackage{csquotes}
\usepackage{graphicx}
\usepackage{pstricks}
\usepackage{lmodern}

\newtheorem{thm}{Theorem}[section]
\newtheorem{lemma}[thm]{Lemma}
\newtheorem{theorem}[thm]{Theorem} 

\newtheorem{definition}[thm]{Definition}

\newtheorem{proposition}[thm]{Proposition}

\newtheorem{remark}[thm]{Remark}

\numberwithin{equation}{section}

\def\rme{{\rme}}

\def\blue{\color{blue}}
\def\red{\color{red}}

\def\R{\mathbb R}
\def\E{\mathbb E}

\def\blue{\color{blue}}
\def\red{\color{red}}

\newcounter{bean}
\newcommand{\benuma}{\setlength{\labelwidth}{.25in}
	
	\begin{list}
		{(\alph{bean})}{\usecounter{bean}}}
	\newcommand{\eenuma}{\end{list}}

\title{Maximum principle for stochastic delay evolution equations with jumps}
\author[1]{Guomin Liu}
\author[2]{Meng Wang}
\affil[1]{School of Mathematical Sciences, Nankai University, Tianjin 300071,
	China. \textup{gmliu@nankai.edu.cn}}
\affil[2]{Center for Applied Mathematics, Tianjin University,
	Tianjin 300072, China. \textup{wmeng\_2206@tju.edu.cn}}
\date{}
\begin{document}

\maketitle

\begin{abstract}
In this paper, we establish a stochastic maximum principle for stochastic delay
evolution equations driven by a cylindrical Wiener process and a
compensated Poisson random measure. The control domain is {assumed to be} convex,
while  state and  control delays are represented by integrals against general
finite measures. Such delays {are allowed to} enter the drift, diffusion and
jump coefficients,  and the terminal cost may also depend on the delayed
state.   We first prove a priori estimates and
well-posedness for stochastic delay evolution equations with jumps and for anticipated
backward stochastic evolution equations with jumps and running
terminal data.   Utilizing convex variations together with a duality argument, we derive a first-order necessary optimality condition. Under suitable convexity assumptions, we further show that this condition is sufficient. Finally, we apply the maximum
principle to a spatial resource management problem with
delayed harvesting.

\smallskip

\end{abstract}

\section{Introduction}
Dependence on the past arises naturally in many dynamical
systems, including population dynamics, resource management,
advertising, and financial management (see, e.g.,
\cite{KM1999}). In addition to memory effects, these systems may be subject
to continuous random fluctuations and sudden disturbances,
which can be modeled by Wiener processes and Poisson random
measures, respectively; see \cite{OS2019} for more details. When the state is spatially distributed, stochastic
partial differential equations provide a natural framework
for describing the dynamics. These equations can  be
formulated as stochastic evolution equations in
infinite-dimensional spaces; see \cite{DPZ2014}.

Motivated by these considerations,  we study an optimal control problem for stochastic delay evolution
equations (SDEEs) with jumps in a separable Hilbert space $H$.
More precisely, we consider the following controlled equation:
\[
\left\{
\begin{aligned}
	dx(t)=&\big[A(t)x(t)+b(t,x_{\mu_1}(t),u_{\mu_2}(t))\big]dt\\
	&+\big[B(t)x(t)+\sigma(t,x_{\mu_1}(t),u_{\mu_2}(t))\big]dw(t)\\
	&+\int_{\mathbb R_0}
	\theta(t,e,x_{\mu_1}(t-),u_{\mu_2}(t))
	\widetilde N(dt,de),\quad t\in[0,T],\\
	x(t)=&\gamma(t),\ u(t)=v_0(t),\quad t\in[-K,0].
\end{aligned}
\right.
\]
Here, $w$ is a cylindrical Wiener process, $\widetilde N$ is a
compensated Poisson random measure, and $A$ and $B$ are random
unbounded linear operators; $x_{\mu_1}(t)$ and $u_{\mu_2}(t)$ denote the delayed state and control, respectively, given by
\[
x_{\mu_1}(t)=\int_{-K}^0x(t+s)\mu_1(ds),
\qquad
u_{\mu_2}(t)=\int_{-K}^0u(t+s)\mu_2(ds),
\]
where $\mu_1$ and $\mu_2$ are finite measures on $[-K,0]$.
The control domain is a convex subset $U$ of a separable
Hilbert space $H_1$.  The control problem is to minimize
\[
J(u(\cdot))=
\mathbb E\bigg[
\int_0^T f(t,x_{\mu_1}(t),u_{\mu_2}(t))\,dt
+\Phi(x_{\mu_1}(T))
\bigg]
\]
over the admissible controls.

 The stochastic
 maximum principle and the dynamic programming principle are two classical approaches to
 stochastic optimal control. For systems with delays,
 the former is often more convenient. Stochastic maximum principles for delayed
 or jump-diffusion systems have been studied extensively. In the finite-dimensional setting, Chen and Wu
 \cite{10cw} studied stochastic control problems
 with pointwise delays. {\O}ksendal,
 Sulem, and Zhang \cite{OSZ2011} established
 necessary and sufficient maximum principles
 for stochastic delay differential equations
 with jumps. Guatteri and Masiero
 \cite{GM2021} considered general finite-measure
 delays in both the state and control, allowing
 the running and terminal costs to depend on
 past trajectories. For other related results,
 we refer to \cite{MS2015,SMS2014,STW2020,GM2025}.
 
Stochastic maximum principles for evolution equations
have been studied in \cite{Bensoussan1983,HP1990}.
Meng and Shen \cite{MS2016} considered a control problem for a stochastic evolution equation with pointwise
delays in both the state and control.
Guatteri, Masiero, and Orrieri \cite{GMO2017}
studied general finite-measure state delays,
allowing the terminal cost to depend on the
state history. {\O}ksendal, Sulem, and Zhang \cite{OSZ2012} established maximum principles for SPDEs with jumps under partial information, considering pointwise state delays and moving-average delays with respect to Lebesgue measure.  Liu, Song, and Wang
\cite{LSW25} established a maximum principle
for recursive optimal control problems governed
by path-dependent stochastic evolution equations. We also refer to \cite{GHWZ2021, OPZ2005,TM2016} for related works.

 In this paper, we study the stochastic maximum principle
 for the control problem stated above.
 The state and control delays are given by integrals with
 respect to general finite measures and enter the drift,
 diffusion and jump coefficients. The terminal cost may
 also depend on the state history. In addition, random
 unbounded linear operators are allowed in both the drift
 and diffusion terms. 
 
 The main difficulty lies in the well-posedness of the
 associated anticipated backward stochastic evolution
 equation with jumps. The delayed terminal cost gives
 rise to a running terminal term of finite variation,
 which need not be absolutely continuous with respect
 to Lebesgue measure. We establish a priori estimates
 and well-posedness for a class of such equations,
 allowing the generator to depend on future values of
 $(p,q,k)$ and the running terminal datum to be
 $H$-valued. We combine the continuation method,
 solution translation, and approximation arguments to
 handle the running terminal term in the presence of
 unbounded operators and Poisson jumps. Based on the well-posedness result, we derive a
 necessary maximum principle by convex variations
 and a duality argument involving the variational
 It\^o formula with jumps.

The paper is organized as follows.
Section~\ref{sec:pre} introduces the notation and the
variational It\^o formula.
Section~\ref{sec:SDEE} establishes estimates and
well-posedness for the forward and anticipated backward
equations with jumps.
Section~\ref{section:smp} proves the necessary and sufficient maximum
principles.
Section~\ref{sec:app} presents the spatial
resource-management application.

\section{Preliminaries}
\label{sec:pre}

Let $X$ and $Y$ be generic Banach spaces. We denote by
$\mathcal{L}(X,Y)$ the space of bounded linear operators from $X$ to $Y$,
and write $\mathcal{L}(X)$ for $\mathcal{L}(X,X)$.
If $X$ and $Y$ are separable Hilbert spaces, we denote by
$\mathcal{L}_2(X,Y)$ the space of \emph{Hilbert--Schmidt operators} from $X$ to $Y$.
We write
$\mathcal{L}_2^0:=\mathcal{L}_2(\mathcal K,H).$

Assume that, on some complete probability space $(\Omega,\mathcal{F},P)$,  $w=\{w(t)\}_{t\in \lbrack 0,T]}$ is a \emph{cylindrical Wiener process}
{ on a separable Hilbert space $\mathcal K$}. Let $\R_0=\R\setminus\{0\}$, and let $\mathcal B(\R_0)$ denote the Borel $\sigma$-field on $\R_0$. Let $N(dt,de)$ be a Poisson random measure on
$\big([0,T]\times \R_0,\mathcal B([0,T])\times \mathcal B(\R_0)\big)$
with compensator $\nu(de)dt$,  where $\nu$ is a $\sigma$-finite measure on $\mathbb R_0$.

Define the compensated Poisson random measure (see \cite{IW1981,TL1994} for more details) by
\[
\widetilde N(dt,de)=N(dt,de)-\nu(de)dt.
\]
 We assume that  $w$ and $N$ are  mutually independent under $P$.  Let $\mathbb F=\{\mathcal F_t\}_{t\geq0}$ with  
	$$\mathcal F_t=\mathcal F_{t}^w\vee\mathcal F_t^N\vee\mathcal N,$$
	for each $t\in [0,T]$; here $\mathcal N$ denotes the class of  all $ P$-null sets of $\mathcal F$.  
	 
Let $E$ denote a generic
separable Hilbert space with norm $\Vert \cdot \Vert _{E}$. We use the following spaces.
\begin{itemize}
	\item For any $\sigma $-algebra $\mathcal{G}$, $L^{2}(\mathcal{G};E)$ is the
	set of all $\mathcal{G}$-measurable random variables $\xi $ taking values in 
	$E$ such that $\mathbb{E}[ \Vert \xi \Vert _{E}^{2}] <\infty.$
	\item $L^{2}(0,T;E)$ denotes the set of all $E$-valued deterministic { measurable}
	processes $\phi =\{\phi (t),\ t\in \lbrack 0,T]\}$ such that 
	\begin{equation*}
		\int_{0}^{T}\Vert \phi (t)\Vert _{E}^{2}dt<\infty .
	\end{equation*}
	
	\item $L_{\mathbb{F}}^{2}(0,T;E)$ denotes the set of all $E$-valued $\mathbb{%
		F}$-{progressively measurable} processes $\phi =\{\phi (t,\omega ),\\ (t,\omega )\in \lbrack
	0,T]\times \Omega \}$ such that 
	\begin{equation*}
		\mathbb{E}\Big[ \int_{0}^{T}\Vert \phi (t)\Vert _{E}^{2}dt\Big] <\infty .
	\end{equation*}
	
	\item $C_{\mathbb{F}}^{2}(0,T;E)\ $($D_{\mathbb{F}}^{2}(0,T;E),$ resp.)  is
	the set of all $E$-valued $\mathbb{F}$-adapted continuous (c\`{a}dl\`{a}g$,$
	resp.) processes $\phi =\{\phi (t,\omega ),\ (t,\omega )\in \lbrack
	0,T]\times \Omega \}$ such that 
	\begin{equation*}
		\mathbb{E}\Big[\sup_{t\in[0, T]}\Vert \phi (t)\Vert _{E}^{2}\Big]<\infty .
	\end{equation*}
   \item $L^2_{\nu}(\R_0;H)$ denotes  the space of measurable functions $r(\cdot):\R_0\to H$  such that
		\[\|r(\cdot)\|_\nu^2=\int_{\R_0}\|r(e)\|_H^2\nu(de)
		<\infty.\]
        {\item $L_{\nu,\mathbb F}^{2}(0,T;H)$ denotes the space of all
$\mathcal P$-measurable processes
$r=\{r(t,\omega,\cdot),\ (t,\omega)\in[0,T]\times\Omega\}$ with values in $L_\nu^2(\mathbb R_0;H)$, satisfying
\[
\E\Big[\int_0^T\|r(t,\cdot)\|_\nu^2dt\Big]
=
\E\Big[\int_0^T\int_{\R_0}
\|r(t,e)\|_H^2\nu(de)dt\Big]<\infty,
\]
where  $\mathcal P$ denotes the $\mathbb F$-predictable $\sigma$-field on $[0,T]\times \Omega.$}
        \item Given an $\mathbb{F}$-adapted finite-variation process  $F$ on $[0,T]$, $L_{\mathbb{F}%
		,F}^{2}(0,T;E)$ denotes the set of all $E$-valued progressively measurable
	processes $\phi$ satisfying 
	\begin{equation*}
		\mathbb{E}\Big[ \int_{0}^{T}\Vert \phi (t)\Vert _{E}^{2}d|F|_v(t)\Big] %
		<\infty,
	\end{equation*}
	where $|F|_v$ is the total variation process of $F$. In particular, when $%
	F(t)=t$, $L_{\mathbb{F},F}^{2}(0,T;E)$ coincides with $L_{\mathbb{F}%
	}^{2}(0,T;E).$
\end{itemize}
{ Throughout the paper, when no confusion can arise, we suppress the dependence
on $\omega$ in the notation of stochastic processes and random variables.}

Let $V$ and $H$ be two  separable Hilbert spaces such that $V$ is continuously and
densely embedded in $H$. Identify $H$ with its dual space $H^{\ast }$ and
denote by $V^{\ast }$ the dual space of $V$. Then we have $V\subset
H=H^{\ast }\subset V^{\ast }$. Denote by $\left\langle \cdot ,\cdot
\right\rangle _{H}$ (resp. $\left\langle \cdot ,\cdot \right\rangle _{\ast }$%
) the scalar product in $H$ (resp.  the duality product between $V^{\ast }$ and $V$%
). We call $(V,H,V^{\ast })$ a \emph{Gelfand triple}.

Consider three processes $\{v(t,\omega ),\ (t,\omega )\in \lbrack 0,T]\times
\Omega \}$, 
$\{J(t,\omega ),\ (t,\omega )\in \lbrack 0,T]\times \Omega \}$
and $\{v^{\ast }(t,\omega ),\ (t,\omega )\in \lbrack 0,T]\times \Omega \}$
with values in $V$, $H$ and $V^{\ast }$, respectively. Assume that $v(t,\omega )$ is
measurable with respect to $(t,\omega )$ and   $\mathcal{F}_{t}$-measurable
with respect to $\omega $ for $t\in \lbrack 0,T]$, and for any $\eta \in V$, the quantity $
\left\langle v^{\ast }(t,\omega ),\eta \right\rangle _{\ast } $ is
measurable with respect to $(t,\omega )$ and $\mathcal{F}_{t}$-measurable
with respect to $\omega $ for $t\in \lbrack 0,T]$. {$J$ is an $H$-valued locally square-integrable c\`adl\`ag martingale and  
we denote by $[J]$ the quadratic variation of $J$. } Suppose $F$ is a real-valued
adapted c\`{a}dl\`{a}g finite-variation process on $[0,T]$, and $\zeta\in L_{\mathbb{F}%
	,F}^{2}(0,T;H)$, $v^{\ast }\in L_{\mathbb{F}}^{2}(0,T;V^{\ast })$, $v\in L_{%
	\mathbb{F}}^{2}(0,T;V)$. 
    
The following It\^o formula can be found in \cite[Theorem 1]{82gk}.
\begin{lemma}
	\label{Ito-lemma} Suppose that for each $\varphi \in V$, it holds for almost all $(t,\omega )\in \lbrack 0,T]\times \Omega $ that
	\begin{equation*}
		\left\langle v(t),\varphi \right\rangle _{H}=\int_{0}^{t}\left\langle
		v^{\ast }(s),\varphi \right\rangle _{\ast }ds+\int_{(0,t]}\left\langle
		\zeta(s),\varphi \right\rangle_{H} dF(s)
        +\left\langle J(t),\varphi \right\rangle
		_{H}.
	\end{equation*}
	Then there exists an adapted c\`{a}dl\`{a}g $H$-valued process $h(\cdot )$
	such that
	\begin{itemize}
		\item[(i)] for almost all $(t,\omega )\in \lbrack 0,T]\times
		\Omega $, $h(t, \omega)=v(t,\omega)$;
		
		\item[(ii)] for $t\in \lbrack 0,T]$, it holds almost surely that
		\begin{equation}  \label{e:ito-lemma}
			\begin{aligned} \Vert h(t)\Vert _{H}^{2}=&\Vert h(0)\Vert
				_{H}^{2}+2\int_{0}^{t}\left\langle v^{\ast }(s),v(s)\right\rangle _{\ast
				}ds+2\int_{(0,t]}\left\langle h(s),\zeta(s)\right\rangle_{H} dF(s)\\
				&-\int_{(0,t]}\Vert \zeta(s)\Vert _{H}^{2}\Delta F(s)dF(s)+2\int_{0}^{t}\left\langle h(s-),dJ(s)\right\rangle _{H}+[
				J] (t),
			\end{aligned}
		\end{equation}
		where $\Delta F(s) = F(s) -F(s-)$.
	\end{itemize}
\end{lemma}
\section{SDEEs and ABSEEs with jumps}\label{sec:SDEE}
This section presents well-posedness results and a priori estimates for stochastic delay evolution equations (SDEEs) and anticipated backward stochastic evolution equations (ABSEEs) with Poisson jump terms.
\subsection{SDEEs with jumps}
Let $
	A:[0,T]\times \Omega \rightarrow \mathcal{L}(V,V^{\ast })$, 
	$B:[0,T]\times \Omega \rightarrow \mathcal{L}(V,\mathcal{L}_{2}^{0})$	be random unbounded linear operators 
and $
	b:[0,T]\times \Omega \times  H\rightarrow H$,  $\sigma :[0,T]\times
	\Omega \times H \rightarrow \mathcal{L}_{2}^{0}$, $\theta:[0,T]\times
	\Omega \times \R_0\times H \rightarrow H$
be nonlinear coefficients.
We consider the stochastic delay evolution equation with jumps:
\begin{equation}\label{sdeej}
\left\{
\begin{aligned}
dx(t)&=\big[A(t)x(t)+b\big(t,x_{\mu_1}(t)\big)\big]dt+\big[B(t)x(t)+\sigma\big(t,x_{\mu_1}(t)\big)\big]dw(t)\\&\hspace{1em}+\int_{\R_0}\theta\big(t,e,x_{\mu_1}(t-)\big)\tilde N(dt,de), \quad t\in[0,T],\\
x(t)&=\gamma(t),\quad t\in[-K,0],
\end{aligned}
\right.
\end{equation}
where, for the finite measure $\mu_1$ on $[-K,0]$,
\begin{align*}
x_{\mu_1}(t):=\int_{-K}^0x(t+s)\mu_1(ds),
\end{align*}
{and for a c\`adl\`ag process $x$, we write
$x_{\mu_1}(t-)
:=
\lim_{r\uparrow t}x_{\mu_1}(r).$  We extend the filtration to $[-K,0)$ by setting
$\mathcal F_t=\mathcal F_0$ for $t\in[-K,0)$.}

We impose the following conditions.
\begin{itemize}
\item[(A1)] For each $x\in H$, $b(\cdot ,\cdot ,x)$ and $
	\sigma (\cdot ,\cdot ,x)$ are progressively measurable and $\theta(\cdot,\cdot,\cdot,x)$ is
$\mathcal P\otimes\mathcal B(\mathbb R_0)/\mathcal B(H)$-measurable.
Moreover, $b(\cdot ,\cdot
	,0)\in L_{\mathbb{F}}^{2}(0,T;H)$, $\sigma (\cdot,\cdot,0)\in L_{\mathbb{F}
	}^{2}(0,T;\mathcal L_2^0)$, $\theta(\cdot,\cdot,\cdot,0)\\ \in L^2_{\nu,\mathbb F}(0,T;H)$ and {$ \gamma(\cdot )\in 
		C(-K,0;H)$}.
	
	\item[(A2)] For each $u\in V,$ $A(\cdot ,\cdot )u$ and $B(\cdot
	,\cdot )u$ are progressively measurable. There exist $\alpha >0$ and $%
	\lambda \in \mathbb{R}$ such that for each $(t,\omega )\in \lbrack
	0,T]\times \Omega $, 
	\begin{equation*}
		2\left\langle A(t)u,u\right\rangle _{\ast }+\Vert B(t)u\Vert _{\mathcal{L}%
			_{2}^{0}}^{2}\leq -\alpha \Vert u\Vert _{V}^{2}+\lambda \Vert u\Vert
		_{H}^{2},\text{ for all }u\in V.
	\end{equation*}
	
	\item[(A3)] There exists a constant $K_{1}>0$ such that, for each $(t,\omega )\in \lbrack 0,T]\times \Omega $, 
	\begin{equation*}
		\Vert A(t)u\Vert _{\ast }\leq K_{1}\Vert u\Vert _{V},\text{ for all }%
		u\in V.
	\end{equation*}
	\item[(A4)] There exists a constant $L_1$ such that the following Lipschitz condition holds: for almost all
	$(t,\omega )\in \lbrack 0,T]\times \Omega $ and all $x,x'\in H$,
	{\begin{align*}
		&  \Vert b(t,x)-b(t,x')\Vert
		_{H}^{2}+\Vert \sigma (t,x)-\sigma (t,x')\Vert _{\mathcal{L}
			_{2}^{0}}^{2}\\&\hspace{1em}+\int_{\R_0}\|\theta(t,e,x)-\theta(t,e,x')\|_H^2\nu(de)\leq L_1\|x-x'\|_H^2.
	\end{align*}}

\end{itemize}

Conditions {(A2)} and {(A3)} yield, with a constant $C_{1}$ depending only 
on $\lambda$ and $K_{1}$,
\begin{equation}
	\Vert B(t)u\Vert _{\mathcal{L}_{2}^{0}}\leq C_{1}\Vert u\Vert _{V},\text{
		for all }u\in V.  \label{Myeq2-41}
\end{equation}
\begin{definition}
	\label{def:SDEE} A process $x(\cdot )\in L_{\mathbb F}^{2}(0,T;V)\cap D^2_{\mathbb F}(-K,T;H) $ is
	called a solution to \eqref{sdeej} if $P$-a.s., {for every $t\in[-K,T]$,} the following identities hold in $V^{\ast }$:
	\begin{equation*}
		\left\{ \begin{aligned} x(t)=&
			\gamma(0)+\int_{0}^{t}A(s)x(s)ds+\int_{0}^{t}b(s,x_{\mu_1}(s))ds \\ &
			+\int_{0}^{t}\big[B(s)x(s)+\sigma (s,x_{\mu_1}(s))\big]dw(s)\\&+\int_0^t\int_{\R_0}\theta\big(s,e,x_{\mu_1}(s-)\big)\tilde N(ds,de),\quad t\in \lbrack 0,T], \\ x(t)=&
			\gamma(t),\quad t\in \lbrack -K,0), \end{aligned}\right.
	\end{equation*}
	or, equivalently, {$P$-a.s., for every $t\in[-K,T]$,} and all $\varphi \in V$, the following identities hold:
	\begin{equation*}
		\left\{ \begin{aligned} \left\langle x(t),\varphi \right\rangle _{H}=&
			\left\langle \gamma(0),\varphi \right\rangle _{H}+\int_{0}^{t}\left\langle
			A(s)x(s),\varphi \right\rangle _{\ast }ds+\int_{0}^{t}\left\langle
			b(s,x_{\mu_1}(s)),\varphi \right\rangle _{H}ds \\ & +\int_{0}^{t}\Big< \big[
			B(s)x(s)+\sigma (s,x_{\mu_1}(s))\big]dw(s),\varphi\Big>_H\\&+\int_0^t\Big<\int_{\R_0}\theta\big(s,e,x_{\mu_1}(s-)\big)\tilde N(ds,de),\varphi\Big>_H,\quad t\in \lbrack 0,T], \\
			x(t)=& \gamma(t),\quad t\in \lbrack -K ,0). \end{aligned}\right.
	\end{equation*}
\end{definition}
We first give the moment and stability estimates for solutions.
{\begin{theorem}
	\label{estimate}
	Assume that conditions {(A1)}-{(A4)} hold. Suppose that $x(\cdot)$
	is a solution to equation~\eqref{sdeej}. Then
	\begin{align} \label{es-x}
			& \mathbb{E}\Big[\sup\limits_{t\in[0,T]}\Vert x(t)\Vert _{H}^{2}\Big]
			+\mathbb{E}\int_{0}^{T}\Vert x(t)\Vert _{V}^{2}dt \leq C\bigg\{\E\Big[\sup_{t\in[-K,0]}\|\gamma(t)\|^2_H\Big] \notag \\
			& \hspace{2em}+
			\mathbb{E}\int_{0}^{T}\Big(
			\Vert b(t,0)\Vert _{H}^{2}
			+\Vert \sigma(t,0)\Vert _{\mathcal{L}_{2}^{0}}^{2}
			\Big)dt  +\mathbb{E}\int_0^T\int_{\R_0}
			\Vert \theta(t,e,0)\Vert_H^2\nu(de)dt
			\bigg\}.
	\end{align}
	Here $C>0$ is a constant depending on $\lambda,\alpha,K_1,L_1,T$ and $\mu_1$.

	Moreover, if $x'(\cdot)$ is a solution to \eqref{sdeej} with
	$(b,\sigma,\theta,\gamma)$ replaced by
	$(b',\sigma',\theta',\gamma')$, then
	\begin{equation} \label{es-difference}
		\begin{aligned}
			& \mathbb{E}\Big[\sup\limits_{t\in[0,T]}
			\Vert x(t)-x'(t)\Vert _{H}^{2}\Big]
			+\mathbb{E}\int_{0}^{T}\Vert x(t)-x'(t)\Vert _{V}^{2}dt
			\\
			& \leq C\bigg\{\E\Big[\sup_{t\in[-K,0]}\|\gamma(t)-\gamma'(t)\|^2_H\Big]+
			\mathbb{E}\int_{0}^{T}
			\Vert b(t,x'_{\mu_1}(t))-b'(t,x'_{\mu_1}(t))\Vert _{H}^{2}dt
			\\&\hspace{3em}+\mathbb{E}\int_{0}^{T}
			\Vert \sigma(t,x'_{\mu_1}(t))
			-\sigma'(t,x'_{\mu_1}(t))\Vert _{\mathcal{L}_{2}^{0}}^{2}dt
			\\
			&\hspace{3em}
			+\mathbb{E}\int_0^T\int_{\R_0}
			\Vert \theta(t,e,x'_{\mu_1}(t-))
			-\theta'(t,e,x'_{\mu_1}(t-))\Vert_H^2\nu(de)dt
			\bigg\}.
		\end{aligned}
	\end{equation}
\end{theorem}

\begin{proof}
	It suffices to prove \eqref{es-difference}, since \eqref{es-x} follows by taking
	 $\gamma'\equiv0$, $b'\equiv0$, $\sigma'\equiv0$ and
	$\theta'\equiv0$. Set
	\[
		\hat{x}(t)=x(t)-x'(t),\quad  t\in[-K,T].
	\]
	Applying the It\^{o} formula with jumps in Lemma~\ref{Ito-lemma} to the difference, we obtain, for $t\in[0,T]$,
	\begin{align*}
		&\Vert \hat{x}(t)\Vert _H^2-\Vert \hat{x}(0)\Vert _H^2 
		\\&=2\int_0^t
		\left\langle A(s)\hat{x}(s),\hat{x}(s)\right\rangle _*ds
		+2\int_0^t
		\left\langle b(s,x_{\mu_1}(s))-b'(s,x'_{\mu_1}(s)),
		\hat{x}(s)\right\rangle _Hds
		\\
		&\hspace{1em}+2\int_0^t
		\left\langle \hat{x}(s),
		\big[B(s)\hat{x}(s)+\sigma(s,x_{\mu_1}(s))
		-\sigma'(s,x'_{\mu_1}(s))\big]dw(s)
		\right\rangle _H
		\\
		&\hspace{1em}+\int_0^t
		\Big\Vert B(s)\hat{x}(s)+\sigma(s,x_{\mu_1}(s))
		-\sigma'(s,x'_{\mu_1}(s))\Big\Vert_{\mathcal{L}_{2}^{0}}^2ds
		\\
		&\hspace{1em}+\int_0^t\int_{\R_0}
		\Big\Vert \theta(s,e,x_{\mu_1}(s-))
		-\theta'(s,e,x'_{\mu_1}(s-))\Big\Vert_H^2N(ds,de)
		\\
		&\hspace{1em}+2\int_0^t\int_{\R_0}
		\left\langle \hat{x}(s-),
		\theta(s,e,x_{\mu_1}(s-))
		-\theta'(s,e,x'_{\mu_1}(s-))
		\right\rangle_H\tilde N(ds,de).
	\end{align*}
Using (A2) in this identity gives
	\begin{align*}
		\Vert \hat{x}(t)\Vert _{H}^{2}& \leq \Vert \hat{x}(0)\Vert _{H}^{2}-\alpha
		\int_{0}^{t}\Vert \hat{x}(s)\Vert _{V}^{2}ds+(\lambda +1)\int_{0}^{t}\Vert 
		\hat{x}(s)\Vert _{H}^{2}ds \\
		& \hspace{1em}+\int_{0}^{t}\Vert b(s,x_{\mu_1}(s))-b^{\prime }(s,x_{\mu_1}'(s))\Vert _{H}^{2}ds+\int_{0}^{t}\Vert \sigma (s,x_{\mu_1}(s))-\sigma ^{\prime
		}(s,x_{\mu_1}'(s))\Vert_{\mathcal{L}_{2}^{0}}^{2}ds\\
&\hspace{1em}+\int_0^t\int_{\mathbb R_0}
\|\theta(s,e,x_{\mu_1}(s-))-\theta'(s,e,x'_{\mu_1}(s-))\|_H^2{ N(ds,de)}  \\
		& \hspace{1em}+2\int_{0}^{t}\big<B(s)\hat{x}(s),\sigma (s,x_{\mu_1}(s))-\sigma
		'(s,x_{\mu_1}'(s))\big>_{\mathcal{L}_{2}^{0}}ds \\
		& \hspace{1em}+2\int_{0}^{t}\left\langle \big[B(s)\hat{x}(s)+\sigma
		(s,x_{\mu_1}(s))-\sigma ^{\prime }(s,x_{\mu_1}'(s))\big]dw(s),\hat{x}(s)\right\rangle
		_{H}\\
&\hspace{1em}+2\int_0^t\int_{\mathbb R_0}
\left\langle \hat x(s-),
\theta(s,e,x_{\mu_1}(s-))-\theta'(s,e,x'_{\mu_1}(s-))\right\rangle_H \tilde N(ds,de).
	\end{align*}
    Using \eqref{Myeq2-41}, the triangle
	inequality, and the inequality $2ab\leq pa^{2}+b^{2}/p$ for $p>0$, we obtain
	\begin{align}
		\label{basic-jump-estimate}
&\Vert \hat{x}(t)\Vert _{H}^{2} \leq \Vert \hat{x}(0)\Vert _{H}^{2}-\frac{\alpha}{2}
		\int_{0}^{t}\Vert \hat{x}(s)\Vert _{V}^{2}ds+(\lambda +1)\int_{0}^{t}\Vert 
		\hat{x}(s)\Vert _{H}^{2}ds 
		\nonumber\\
		&+\int_0^t
		\Vert b(s,x_{\mu_1}(s))-b'(s,x'_{\mu_1}(s))\Vert_H^2ds
		+\big(1+\tfrac{2C_1^2}{\alpha}\big)\int_0^t
		\Vert \sigma(s,x_{\mu_1}(s))
		-\sigma'(s,x'_{\mu_1}(s))\Vert_{\mathcal{L}_{2}^{0}}^2ds\nonumber
		\\
		&+\int_0^t\int_{\R_0}
		\Vert \theta(s,e,x_{\mu_1}(s-))
		-\theta'(s,e,x'_{\mu_1}(s-))\Vert_H^2N(ds,de)
		\\
		&+2\int_0^t
		\left\langle \hat{x}(s),
		\big[B(s)\hat{x}(s)+\sigma(s,x_{\mu_1}(s))
		-\sigma'(s,x'_{\mu_1}(s))\big]dw(s)
		\right\rangle_H
		\nonumber\\
		&+2\int_0^t\int_{\R_0}
		\left\langle \hat{x}(s-),
		\theta(s,e,x_{\mu_1}(s-))
		-\theta'(s,e,x'_{\mu_1}(s-))
		\right\rangle_H\tilde N(ds,de)\nonumber.
	\end{align}
Taking expectations in \eqref{basic-jump-estimate} yields
	\begin{align}
		\label{es-normV-jump}
	&\mathbb{E}\int_0^t\Vert \hat{x}(s)\Vert_V^2ds
		\leq C\bigg\{
		\mathbb{E}\Vert \hat{x}(0)\Vert_H^2
		+\mathbb{E}\int_0^t\Vert \hat{x}(s)\Vert_H^2ds\nonumber\\
&\quad
		+\mathbb{E}\int_0^t
		\Vert b(s,x_{\mu_1}(s))-b'(s,x'_{\mu_1}(s))\Vert_H^2ds
		+\mathbb{E}\int_0^t
		\Vert \sigma(s,x_{\mu_1}(s))
		-\sigma'(s,x'_{\mu_1}(s))\Vert_{\mathcal{L}_{2}^{0}}^2ds
		\nonumber\\
&\quad+\mathbb{E}\int_0^t\int_{\R_0}
		\Vert \theta(s,e,x_{\mu_1}(s-))
		-\theta'(s,e,x'_{\mu_1}(s-))\Vert_H^2\nu(de)ds
		\bigg\}.
	\end{align}
For the Wiener integral, the Burkholder--Davis--Gundy inequality gives
	\begin{align}
		\label{bdg-wiener-jump}
		&\mathbb{E}\Big[
		\sup_{t\in[0,T]}
		\Big|
		\int_0^t
		\left\langle \hat{x}(s),
		\big[B(s)\hat{x}(s)+\sigma(s,x_{\mu_1}(s))
		-\sigma'(s,x'_{\mu_1}(s))\big]dw(s)
		\right\rangle_H
		\Big|
		\Big]
		\nonumber\\
		&\leq\frac18\mathbb{E}\Big[
		\sup_{t\in[0,T]}\Vert \hat{x}(t)\Vert_H^2
		\Big]
		+C\mathbb{E}\int_0^T\Vert \hat{x}(s)\Vert_V^2ds
		+C\mathbb{E}\int_0^T
		\Vert \sigma(s,x_{\mu_1}(s))
		-\sigma'(s,x'_{\mu_1}(s))\Vert_{\mathcal{L}_{2}^{0}}^2ds .
	\end{align}
For the compensated Poisson integral, the Burkholder--Davis--Gundy inequality
	gives
	\begin{align}
		\label{bdg-poisson-jump}
		&\mathbb{E}\Big[
		\sup_{t\in[0,T]}
		\Big|
		\int_0^t\int_{\R_0}
		\left\langle \hat{x}(s-),
		\theta(s,e,x_{\mu_1}(s-))
		-\theta'(s,e,x'_{\mu_1}(s-))
		\right\rangle_H\tilde N(ds,de)
		\Big|
		\Big]
		\nonumber\\
		\leq&\frac18\mathbb{E}\Big[
		\sup_{t\in[0,T]}\Vert \hat{x}(t)\Vert_H^2
		\Big]
+C\mathbb{E}\int_0^T\int_{\R_0}
		\Vert \theta(s,e,x_{\mu_1}(s-))
		-\theta'(s,e,x'_{\mu_1}(s-))\Vert_H^2\nu(de)ds .
	\end{align}
For the integral against the Poisson random measure, we have
	\begin{align}
		\label{jump-fv-term}
		&\mathbb{E}\Big[
		\sup_{t\in[0,T]}
		\int_0^t\int_{\R_0}
		\Vert \theta(s,e,x_{\mu_1}(s-))
		-\theta'(s,e,x'_{\mu_1}(s-))\Vert_H^2N(ds,de)
		\Big]
		\nonumber\\
		&=\mathbb{E}\int_0^T\int_{\R_0}
		\Vert \theta(s,e,x_{\mu_1}(s-))
		-\theta'(s,e,x'_{\mu_1}(s-))\Vert_H^2\nu(de)ds .
	\end{align}

	We take the supremum over $t\in[0,\tau]$, where $\tau\in(0,T]$, and then
	take expectations in \eqref{basic-jump-estimate}. Combining
	\eqref{es-normV-jump}, \eqref{bdg-wiener-jump},
	\eqref{bdg-poisson-jump} and \eqref{jump-fv-term} with {(A4)} and the finiteness of $\mu_1$, we obtain
	\begin{align*}
&\mathbb{E}\Big[\sup_{t\in[0,\tau]}
		\Vert \hat{x}(t)\Vert_H^2\Big]
		+\mathbb{E}\int_0^\tau\Vert \hat{x}(s)\Vert_V^2ds\leq C\bigg\{
		\mathbb{E}\Vert \hat{x}(0)\Vert_H^2
		+\mathbb{E}\int_0^\tau\Vert \hat{x}(s)\Vert_H^2ds\nonumber\\
&\quad\quad
		+\mathbb{E}\int_0^\tau
		\Vert b(s,x_{\mu_1}(s))-b'(s,x'_{\mu_1}(s))\Vert_H^2ds
		+\mathbb{E}\int_0^\tau
		\Vert \sigma(s,x_{\mu_1}(s))
		-\sigma'(s,x'_{\mu_1}(s))\Vert_{\mathcal{L}_{2}^{0}}^2ds
		\nonumber\\
&\quad+\mathbb{E}\int_0^\tau\int_{\R_0}
		\Vert \theta(s,e,x_{\mu_1}(s-))
		-\theta'(s,e,x'_{\mu_1}(s-))\Vert_H^2\nu(de)ds
		\bigg\}\\&\leq C\bigg\{
		\mathbb{E}\big[\sup_{t\in[-K,0]}\Vert \gamma(t)-\gamma'(t)\Vert_H^2\big]
	+\mathbb{E}\int_0^\tau\sup_{r\in [0,s]}\Vert \hat{x}(r)\Vert_H^2ds\nonumber\\
&\quad
		+\mathbb{E}\int_0^\tau
		\Vert b(s,x'_{\mu_1}(s))-b'(s,x'_{\mu_1}(s))\Vert_H^2ds
		+\mathbb{E}\int_0^\tau
		\Vert \sigma(s,x'_{\mu_1}(s))
		-\sigma'(s,x'_{\mu_1}(s))\Vert_{\mathcal{L}_{2}^{0}}^2ds
		\nonumber\\
&\quad+\mathbb{E}\int_0^\tau\int_{\R_0}
		\Vert \theta(s,e,x'_{\mu_1}(s-))
		-\theta'(s,e,x'_{\mu_1}(s-))\Vert_H^2\nu(de)ds
		\bigg\}.\nonumber
	\end{align*}
	Gronwall's inequality yields \eqref{es-difference}.
\end{proof}}
We next establish the well-posedness for \eqref{sdeej}.

\begin{theorem}
	\label{exu}
	Assume that conditions {(A1)}-{(A4)} hold. Then equation~\eqref{sdeej}
	admits a unique solution $x(\cdot )\in L_{\mathbb F}^{2}(0,T;V)\cap D^2_{\mathbb F}(-K,T;H)$.
\end{theorem}
\begin{proof}
	Fix any adapted process $X(\cdot)\in L_{\mathbb F}^{2}(0,T;V)\cap D^2_{\mathbb F}(-K,T;H) $ satisfying
	$X(t)=\gamma(t)$ for $t\in[-K,0]$,
	and consider the linear stochastic evolution equation with jumps:
	\begin{equation*}
		\left\{
		\begin{aligned}
			dx(t)=&\big[A(t)x(t)+b(t,X_{\mu_1}(t))\big]dt
			+\big[B(t)x(t)+\sigma(t,X_{\mu_1}(t))\big]dw(t)\\
			&+\int_{\R_0}\theta(t,e,X_{\mu_1}(t-))\tilde N(dt,de),
			\quad t\in[0,T],\\
			x(t)=&\gamma(t),\quad  t\in[-K,0].
		\end{aligned}
		\right.
	\end{equation*}
	By \cite[Theorem 3.1]{zhao09}, 
    the linear equation has a unique solution $x(\cdot )\in L_{\mathbb F}^{2}(0,T;V)\cap D^2_{\mathbb F}(-K,T;H) $.
	Define the solution mapping $\mathbb I$ by $\mathbb I(X)=x$. For two adapted processes $X(\cdot)$ and $X'(\cdot)$ belonging to $ L_{\mathbb F}^{2}(0,T;V)\cap D^2_{\mathbb F}(-K,T;H) $ and satisfying the same
	initial condition on $[-K,0]$, let
	\[
		\mathbb I(X)=x,\qquad \mathbb I(X')=x',
	\]
	and set
	\[
		\hat X(t)=X(t)-X'(t),\qquad
		\hat x(t)=x(t)-x'(t),\quad  t\in[-K,T].
	\]
	Then $\hat X(t)=0$ and $\hat x(t)=0$ for $t\in[-K,0]$. Moreover,
	$\hat x(\cdot)$ satisfies
	\begin{equation*}
		\left\{
		\begin{aligned}
			d\hat x(t)=&\big[A(t)\hat x(t)
			+b(t,X_{\mu_1}(t))-b(t,X'_{\mu_1}(t))\big]dt\\
			&+\big[B(t)\hat x(t)
			+\sigma(t,X_{\mu_1}(t))-\sigma(t,X'_{\mu_1}(t))\big]dw(t)\\
			&+\int_{\R_0}
			\big[\theta(t,e,X_{\mu_1}(t-))
			-\theta(t,e,X'_{\mu_1}(t-))\big]\tilde N(dt,de),
			\quad t\in[0,T],\\
			\hat x(t)=&0,\quad  t\in[-K,0].
		\end{aligned}
		\right.
	\end{equation*}
	Estimate \eqref{es-difference} gives, for a positive constant $C$ depending on $\lambda,\alpha,K_1,L_1,T$ and $\mu_1$,
	\begin{align*}
		&\mathbb{E}\Big[\sup_{t\in[0,T]}\Vert \hat x(t)\Vert_H^2\Big]
		+\mathbb{E}\int_0^T\Vert \hat x(t)\Vert_V^2dt\\
		&\leq
		C\E\bigg\{\int_0^T
		\Vert b(t,X_{\mu_1}(t))-b(t,X'_{\mu_1}(t))\Vert_H^2dt
		+\int_0^T
		\Vert \sigma(t,X_{\mu_1}(t))
		-\sigma(t,X'_{\mu_1}(t))\Vert_{\mathcal{L}_{2}^{0}}^2dt\\
		&\hspace{4em}
		+\int_0^T\int_{\R_0}
		\Vert \theta(t,e,X_{\mu_1}(t-))
		-\theta(t,e,X'_{\mu_1}(t-))\Vert_H^2\nu(de)dt\bigg\} .
	\end{align*}
	By {(A4)}, we have
	\begin{align*}
&\mathbb{E}\Big[\sup_{t\in[0,T]}\Vert \hat x(t)\Vert_H^2\Big]
		+\mathbb{E}\int_0^T\Vert \hat x(t)\Vert_V^2dt\leq
		C\mathbb{E}\int_0^T
		\Vert X_{\mu_1}(t)-X'_{\mu_1}(t)\Vert_H^2dt\\&\leq
		C\E\int_0^T\Big[\sup_{r\in[-K,t]}\Vert \hat X(r)\Vert_H^2\Big]dt=
		C\E\int_0^T\Big[\sup_{r\in[0,t]}\Vert \hat X(r)\Vert_H^2\Big]dt.
\end{align*}
 For any $\delta\in(0,T]$, applying this estimate on
$[0,\delta]$ and using (A4), we obtain
\begin{align*}
&\mathbb{E}\Big[\sup_{t\in[0,\delta]}\Vert \hat x(t)\Vert_H^2\Big]
+\mathbb{E}\int_0^\delta\Vert \hat x(t)\Vert_V^2dt\\
&\leq
C\mathbb{E}\int_0^\delta
\Vert X_{\mu_1}(t)-X'_{\mu_1}(t)\Vert_H^2dt\\
&\leq
C\delta
\Big\{
\mathbb{E}\Big[\sup_{t\in[0,\delta]}\Vert \hat X(t)\Vert_H^2\Big]
+\mathbb{E}\int_0^\delta\Vert \hat X(t)\Vert_V^2dt
\Big\},
\end{align*}
where $C>0$ can be chosen independently of
$\delta\in(0,T]$; it may depend on
$\lambda,\alpha,K_1,L_1,T$ and $\mu_1$.
Choose $\delta>0$ sufficiently small that $C\delta<1$.
Then the solution mapping on $[0,\delta]$ is a contraction and
hence has a unique fixed point.

Applying the contraction argument on successive intervals of length at most
$\delta$, with the solution already constructed up to the left endpoint
of each interval regarded as the prescribed history, we obtain existence
and uniqueness of the solution on the whole interval $[0,T]$.
\end{proof}
\subsection{ABSEEs with jumps}
We study the well-posedness of anticipated backward stochastic
evolution equations (ABSEEs) with jumps and a running terminal term.
These equations will be used to formulate the adjoint equation
for the maximum principle.

Let $\mathcal{M}:[0,T]\times \Omega \rightarrow \mathcal{L}(V,V^{\ast
}), \mathcal{N}:[0,T]\times \Omega \rightarrow \mathcal{L}(\mathcal{L}
_{2}^{0},V^{\ast })$ be unbounded linear
operators and $g: \lbrack
0,T] \times\Omega \times H \times \mathcal{L}_{2}^{0}\times L_{\nu}^2(\R_0;H)\rightarrow H$ be the generator.
 Let $F$ be a real-valued adapted c\`adl\`ag process of finite variation
on $[0,T]$. 

We consider the following ABSEE: 
\begin{equation}
	\left\{ \begin{aligned} p(t)=&
		\xi(T)+\int_{(t,T]}\zeta(s)dF(s)+\int_t^T\Big\{\mathcal{M}(s)p(s)+%
		\mathcal{N}(s)q(s)\\&+\mathbb{E}^{\mathcal{F}_{s}}\Big[\int_{-K}^0g(s,p(s-r),q(s-r),k(s-r,\cdot))\mu_1(dr)\Big]\bigg\}ds
		\\
		&-\int_t^Tq(s)dw(s)-\int_t^T\int_{\R_0}k(s,e)\tilde N(ds,de),\quad t\in \lbrack 0,T], \\ p(t)=&
		\xi(t),\ \ q(t)=\eta(t),\ \ k(t,\cdot)=\rho(t,\cdot),\quad {t\in (T,T+K]}, \end{aligned}\right.
	\label{absee-0}
\end{equation}
where $\xi$, $\eta$, and $\rho$ are terminal conditions acting on $[T,T+K]$, $(T,T+K]$, and $(T,T+K]$,
respectively, while $\zeta$ is the running terminal datum
on $(0,T]$.
 We extend the filtration to $(T,T+K]$ by setting
$\mathcal F_t=\mathcal F_T$ for $t\in(T,T+K]$.

{We impose the following conditions.

\begin{itemize}
\item[(B1)] For each $p\in H$, $q\in\mathcal L_2^0$ and
$k\in L^2_\nu(\R_0;H)$, $g(\cdot,\cdot,p,q,k)$ is progressively
measurable, and
$g(\cdot,\cdot,0,0,0)\in L_{\mathbb F}^2(0,T;H).$
The data satisfy
$\xi\in L_{\mathbb F}^2(T,T+K;H),$ $
\xi(T)\in L^2(\mathcal F_T;H),$ $\eta\in L_{\mathbb F}^2(T,T+K;\mathcal L_2^0),$
$\rho\in L_{\nu,\mathbb F}^2(T,T+K;H)$ and
$\zeta\in L_{\mathbb F,F}^2(0,T;H)$.

	\item[(B2)] For each $v\in V$, $\mathcal M(\cdot,\cdot)v$ and
	$\mathcal N ^*(\cdot,\cdot)v$ are progressively measurable. There exist
	constants $\alpha>0$ and $\lambda\in\mathbb R$ such that, for each
	$(t,\omega)\in[0,T]\times\Omega$,
	\[
		2\left\langle \mathcal M(t)v,v\right\rangle_*
		+\Vert \mathcal N^*(t)v\Vert_{\mathcal L_2^0}^2
		\leq
		-\alpha\Vert v\Vert_V^2+\lambda\Vert v\Vert_H^2,
		\quad  \text{for all }v\in V,
	\]
	where $\mathcal N^*\in\mathcal L(V,\mathcal L_2^0)$ is the adjoint
	operator of $\mathcal N\in\mathcal L(\mathcal L_2^0,V^*)$.

	\item[(B3)] There exists a constant $K_2>0$ such that, for each
	$(t,\omega)\in[0,T]\times\Omega$,
	\[
		\Vert \mathcal M(t)v\Vert_*\leq K_2\Vert v\Vert_V,
		\quad  \text{for all }v\in V.
	\]
\item[(B4)] There exists a positive constant $L_2$ such that for almost all
$(t,\omega)\in[0,T]\times\Omega$ and all
$p,p'\in H$, $q,q'\in\mathcal L_2^0$,
$k,k'\in L^2_\nu(\R_0;H)$,
\begin{align*}
&\Vert g(t,p,q,k)-g(t,p',q',k')\Vert_H^2\\
&\leq L_2\Big(
\Vert p-p'\Vert_H^2
+\Vert q-q'\Vert_{\mathcal L_2^0}^2
+\int_{\R_0}\Vert k(e)-k'(e)\Vert_H^2\nu(de)
\Big).
\end{align*}
	
	\item[(B5)] The total variation $|F|_v$ of $F$ on $[0,T]$ is bounded
	by a constant $K_F$.

\end{itemize}}

As in \eqref{Myeq2-41}, (B2) and (B3) yield 
\begin{equation}
	\Vert \mathcal{N}(t)q\Vert_{V^\ast}\leq C_{2}\Vert q\Vert _{\mathcal{L}%
		_{2}^{0}},\quad \text{for}\  q\in \mathcal{L}_{2}^{0},  \label{Myeq2-41(2)}
\end{equation}
where $C_{2}$ is a constant depending on $\lambda $ and $K_2$.
\begin{remark}
	If $\mathcal{M}$ and $\mathcal{N}$ are the adjoint operators of $A$ and $B$
	respectively, and the latter satisfy (A2)--(A3), then $\mathcal{M}$ and $%
	\mathcal{N}$ satisfy (B2)--(B3).
\end{remark}
\begin{definition}
	\label{def:ABSEE} 
	A triple
	\[
	(p(\cdot),q(\cdot),k(\cdot,\cdot))
	\in
	L_{\mathbb F}^2(0,T;V)\cap D_{\mathbb F}^2(0,T;H)
	\times L_{\mathbb F}^2(0,T;\mathcal L_2^0)
	\times L^2_{\nu,\mathbb F}(0,T;H)
	\]
	is called a solution to ABSEE~\eqref{absee-0} if, $P$-a.s., for every $t\in[0,T+K]$, the following identity
holds in $V^*$:
	\begin{equation}\label{bsde-def1}
		\left\{ \begin{aligned} p(t)=& \xi(T)
			+\int_{(t,T]}\zeta(s)dF(s)+\int_{t}^{T}\Big\{\mathcal{M}(s)p(s)+%
			\mathcal{N}(s)q(s)\\&+\mathbb{E}^{\mathcal{F}_{s}}\Big[\int_{-K}^0g(s,p(s-r),q(s-r),k(s-r,\cdot))\mu_1(dr)\Big]\bigg\}ds
		\\
		&-\int_t^Tq(s)dw(s)-\int_t^T\int_{\R_0}k(s,e)\tilde N(ds,de),\quad t\in \lbrack 0,T],\\ p(t)=& \xi(t),\
			q(t)=\eta(t),
             \ k(t,\cdot)=\rho(t,\cdot),\quad t\in (T,T+K ], \end{aligned}\right.
	\end{equation}%
	or equivalently,  $P$-a.s., for  every $t\in[0,T+K]$ and every $\varphi \in V$, 
	\begin{equation}
		\left\{ \begin{aligned} \left\langle p(t),\varphi \right\rangle _{H}=&
			\left\langle \xi(T) ,\varphi \right\rangle
			_{H}+\int_{(t,T]}\langle\zeta(s),\varphi\rangle_H
			dF(s)+\int_{t}^{T}\left\langle \mathcal{M}(s)p(s)+\mathcal{N}(s)q(s),\varphi \right\rangle
			_{\ast }ds
			\\ & +\int_{t}^{T}\big<\mathbb{E}^{\mathcal{F}_{s}}\Big[\int_{-K}^0g(s,p(s-r),q(s-r),k(s-r,\cdot))\mu_1(dr)\Big],\varphi
			\big>_{H}ds \\ & -\int_{t}^{T}\left\langle q(s)dw(s),\varphi \right\rangle
			_{H}-\int_t^T\Big<\int_{\R_0}k(s,e)\tilde N(ds,de),\varphi\Big>_H,\quad t\in \lbrack 0,T], \\ p(t)=& \xi(t),\ q(t)=\eta(t),\ k(t,\cdot)=\rho(t,\cdot),\quad t\in
			(T,T+K ]. \end{aligned}\right.
	\end{equation}
\end{definition}

The following \emph{a priori} estimate for ABSEE~\eqref{absee-0}
is the counterpart of Theorem~\ref{estimate}.

\begin{theorem}
	\label{es-p}
	Assume (B1)--(B5). Suppose that
	$(p(\cdot),q(\cdot),k(\cdot,\cdot))$ is a solution to
	ABSEE~\eqref{absee-0} associated with
	$(\xi,\eta,\rho,g,\zeta)$. Then, for a positive constant
	$C$ depending on $\lambda,\alpha,L_2,K_2,T,K_F$ and $\mu_1$,
	\begin{equation}
		\label{EQ3-7}
		\begin{aligned}
			& \mathbb{E}\Big[\sup_{t\in[0,T]}\Vert p(t)\Vert_H^2\Big]
			+\mathbb{E}\int_0^T\Vert p(t)\Vert_V^2dt
			+\mathbb{E}\int_0^T\Vert q(t)\Vert_{\mathcal L_2^0}^2dt +\mathbb{E}\int_0^T\int_{\R_0}
			\Vert k(t,e)\Vert_H^2\nu(de)dt \\
			& \leq C\bigg\{
			\mathbb{E}\Vert \xi(T)\Vert_H^2
			+\mathbb{E}\int_T^{T+K}
			\Big(
			\Vert \xi(t)\Vert_H^2
			+\Vert \eta(t)\Vert_{\mathcal L_2^0}^2
			\Big)dt +\mathbb{E}\int_T^{T+K}\int_{\R_0}
			\Vert \rho(t,e)\Vert_H^2\nu(de)dt \\
			&\hspace{2em}
			+\mathbb{E}\int_{(0,T]}
			\Vert \zeta(t)\Vert_H^2\Delta F(t)dF(t)
			+\mathbb{E}
			\Big(
			\int_{(0,T]}\Vert \zeta(t)\Vert_Hd|F|_v(t)
			\Big)^2 \\
			&\hspace{2em}
			+\mathbb{E}
			\Big(
			\int_0^T\Vert g(t,0,0,0)\Vert_Hdt
			\Big)^2
			\bigg\}.
		\end{aligned}
	\end{equation}

	Moreover, let $(p'(\cdot),q'(\cdot),k'(\cdot,\cdot))$ be a solution
	to \eqref{absee-0} associated with
	$(\xi',\eta',\rho',g',\zeta')$. Then the following estimate holds:
	\begin{equation}
		\label{bes-difference}
		\begin{aligned}
			& \mathbb{E}\Big[\sup_{t\in[0,T]}
			\Vert p(t)-p'(t)\Vert_H^2\Big]
			+\mathbb{E}\int_0^T\Vert p(t)-p'(t)\Vert_V^2dt \\
			&\quad
			+\mathbb{E}\int_0^T
			\Vert q(t)-q'(t)\Vert_{\mathcal L_2^0}^2dt
			+\mathbb{E}\int_0^T\int_{\R_0}
			\Vert k(t,e)-k'(t,e)\Vert_H^2\nu(de)dt \\
			& \leq C\Bigg\{
			\mathbb{E}\Vert \xi(T)-\xi'(T)\Vert_H^2 +\mathbb{E}\int_T^{T+K}
			\Big(
			\Vert \xi(t)-\xi'(t)\Vert_H^2
			+\Vert \eta(t)-\eta'(t)\Vert_{\mathcal L_2^0}^2
			\Big)dt \\
			&\hspace{2em}
			+\mathbb{E}\int_T^{T+K}\int_{\R_0}
			\Vert \rho(t,e)-\rho'(t,e)\Vert_H^2\nu(de)dt \\
			&\hspace{2em}
			+\mathbb{E}\int_{(0,T]}
			\Vert \zeta(t)-\zeta'(t)\Vert_H^2\Delta F(t)dF(t)
			+\mathbb{E}
			\Big(
			\int_{(0,T]}
			\Vert \zeta(t)-\zeta'(t)\Vert_Hd|F|_v(t)
			\Big)^2 \\
			&\hspace{2em}
			+\mathbb{E}
			\Big(
			\int_0^T
			\Big\Vert
			\mathbb{E}^{\mathcal F_t}
			\Big[
			\int_{-K}^0
			\Big(
			g(t,p'(t-r),q'(t-r),k'(t-r,\cdot)) \\
			&\hspace{10em}
			-g'(t,p'(t-r),q'(t-r),k'(t-r,\cdot))
			\Big)\mu_1(dr)
			\Big]
			\Big\Vert_Hdt
			\Big)^2
			\Bigg\}.
		\end{aligned}
	\end{equation}
\end{theorem}
\begin{proof}
It suffices to prove \eqref{bes-difference}, which implies \eqref{EQ3-7}
by taking $\xi'\equiv0$, $\eta'\equiv0$, $\rho'\equiv0$,
$\zeta'\equiv0$ and $g'\equiv0$.
Set
\[
\hat p(t)=p(t)-p'(t),\quad 
\hat q(t)=q(t)-q'(t),\quad 
\hat k(t,e)=k(t,e)-k'(t,e),\quad  t\in[0,T],
\]
and
\[
\hat\zeta(t)=\zeta(t)-\zeta'(t),\quad  t\in(0,T].
\]
For the terminal data on $(T,T+K]$, set
\[
\hat\xi(t)=\xi(t)-\xi'(t),\qquad
\hat\eta(t)=\eta(t)-\eta'(t),\qquad
\hat\rho(t,e)=\rho(t,e)-\rho'(t,e),
\]
and $\hat\xi(T)=\xi(T)-\xi'(T)$.
As in the definition of a solution, we extend $(p,q,k)$ and
$(p',q',k')$ to $(T,T+K]$ by their prescribed terminal data
$(\xi,\eta,\rho)$ and $(\xi',\eta',\rho')$, respectively.

Applying It\^o's formula \eqref{e:ito-lemma} to $\Vert\hat p(t)\Vert_H^2$ on
$[t,T]$, we obtain, for $ t\in[0,T]$,
\begin{align*}
&\Vert\hat p(t)\Vert_H^2
+\int_t^T\Vert\hat q(s)\Vert_{\mathcal L_2^0}^2ds
+\int_t^T\int_{\R_0}\Vert\hat k(s,e)\Vert_H^2N(ds,de)\\
&=\Vert\hat\xi(T)\Vert_H^2
+2\int_t^T
\Big\{
\big\langle\mathcal M(s)\hat p(s),\hat p(s)\big\rangle_*
+\big\langle\mathcal N(s)\hat q(s),\hat p(s)\big\rangle_*
\\&\hspace{1em}+\Big\langle\mathbb E^{\mathcal F_s}\Big[
\int_{-K}^0
\Big(
g\big(s,p(s-r),q(s-r),k(s-r,\cdot)\big)\\
&\hspace{4em}-g'\big(s,p'(s-r),q'(s-r),k'(s-r,\cdot)\big)
\Big)\mu_1(dr)
\Big],\hat p(s)\Big\rangle_H
\Big\}ds\\
&\hspace{1em}+2\int_{(t,T]}
\big\langle\hat p(s),\hat\zeta(s)\big\rangle_HdF(s)
+\int_{(t,T]}
\Vert\hat\zeta(s)\Vert_H^2\Delta F(s)dF(s)\\
&\hspace{1em}-2\int_t^T
\big\langle\hat p(s),\hat q(s)dw(s)\big\rangle_H-2\int_t^T\int_{\R_0}
\big\langle\hat p(s-),\hat k(s,e)\big\rangle_H\tilde N(ds,de).
\end{align*}
By (B2)--(B4), Young's inequality, and Jensen's inequality,
we obtain, for some positive constant $\varepsilon$ to be chosen below,
\begin{align}\label{EQ-5}
& \Vert \hat p(t)\Vert_H^2
+\int_t^T\Vert \hat q(s)\Vert_{\mathcal L_2^0}^2ds
+\int_t^T\int_{\R_0}\Vert \hat k(s,e)\Vert_H^2N(ds,de)
\notag\\
&\leq \Vert\hat\xi(T)\Vert_H^2+
2\int_{(t,T]}\big\langle\hat p(s),\hat\zeta(s)\big\rangle_HdF(s)
+\int_{(t,T]}\Vert\hat\zeta(s)\Vert_H^2\Delta F(s)dF(s)
\notag\\
&\hspace{1em}
+\int_t^T
\Bigg\{
-2\varepsilon
\big\langle\mathcal M(s)\hat p(s),\hat p(s)\big\rangle_*
+2(1+\varepsilon)
\big\langle\mathcal M(s)\hat p(s),\hat p(s)\big\rangle_*
\notag\\
&\hspace{4em}
+(1+\varepsilon)
\Vert\mathcal N^*(s)\hat p(s)\Vert_{\mathcal L_2^0}^2
+\frac{1}{1+\varepsilon}
\Vert\hat q(s)\Vert_{\mathcal L_2^0}^2
\notag\\
&\hspace{4em}
+2\Big|
\Big\langle
\mathbb E^{\mathcal F_s}
\Big[
\int_{-K}^0
\Big(
g\big(s,p(s-r),q(s-r),k(s-r,\cdot)\big)
\notag\\
&\hspace{8em}
-g\big(s,p'(s-r),q'(s-r),k'(s-r,\cdot)\big)
\Big)\mu_1(dr)
\Big],
\hat p(s)
\Big\rangle_H
\Big|
\notag\\
&\hspace{4em}
+2\Big|
\Big\langle
\mathbb E^{\mathcal F_s}
\Big[
\int_{-K}^0
\Big(
g\big(s,p'(s-r),q'(s-r),k'(s-r,\cdot)\big)
\notag\\
&\hspace{8em}
-g'\big(s,p'(s-r),q'(s-r),k'(s-r,\cdot)\big)
\Big)\mu_1(dr)
\Big],
\hat p(s)
\Big\rangle_H
\Big|
\Bigg\}ds
\notag\\
&\hspace{1em}
-2\int_t^T
\big\langle \hat q(s)dw(s),\hat p(s)\big\rangle_H
-2\int_t^T\int_{\R_0}
\big\langle\hat p(s-),\hat k(s,e)\big\rangle_H\tilde N(ds,de)\\
&\leq
\Vert\hat\xi(T)\Vert_H^2+2\sup_{s\in[t,T]}\Vert\hat p(s)\Vert_H
\int_{(t,T]}\Vert\hat\zeta(s)\Vert_Hd|F|_v(s)
+\int_{(t,T]}\Vert\hat\zeta(s)\Vert_H^2\Delta F(s)dF(s)
\notag\\
&\hspace{1em}
+\int_t^T
\Bigg\{
2\varepsilon K_2\Vert\hat p(s)\Vert_V^2
+(1+\varepsilon)
\Big(
-\alpha\Vert\hat p(s)\Vert_V^2
+\lambda\Vert\hat p(s)\Vert_H^2
\Big)
+\frac{1}{1+\varepsilon}
\Vert\hat q(s)\Vert_{\mathcal L_2^0}^2
\notag\\
&\hspace{4em}
+\frac{4L_2}{{\varepsilon^2}}\Vert\hat p(s)\Vert_H^2+\frac{{\varepsilon^2}\mu_1([-K,0])}{4}
\mathbb E^{\mathcal F_s}
\Big[
\int_{-K}^0
\Big(
\Vert\hat p(s-r)\Vert_H^2
+\Vert\hat q(s-r)\Vert_{\mathcal L_2^0}^2
\notag\\
&\hspace{15em}
+\int_{\R_0}\Vert\hat k(s-r,e)\Vert_H^2\nu(de)
\Big)\mu_1(dr)
\Big]
\Bigg\}ds
\notag\\
&\hspace{1em}
+2\sup_{s\in[t,T]}\Vert\hat p(s)\Vert_H
\int_t^T
\Big\Vert
\mathbb E^{\mathcal F_s}
\Big[
\int_{-K}^0
\Big(
g\big(s,p'(s-r),q'(s-r),k'(s-r,\cdot)\big)
\notag\\
&\hspace{13em}
-g'\big(s,p'(s-r),q'(s-r),k'(s-r,\cdot)\big)
\Big)\mu_1(dr)
\Big]
\Big\Vert_Hds
\notag\\
&\hspace{1em}
-2\int_t^T
\big\langle \hat q(s)dw(s),\hat p(s)\big\rangle_H
-2\int_t^T\int_{\R_0}
\big\langle\hat p(s-),\hat k(s,e)\big\rangle_H\tilde N(ds,de).\notag
\end{align}
Taking expectations in \eqref{EQ-5} and using the compensation
formula, Jensen's inequality, and (B4), we obtain
\begin{align*}
& \mathbb E\big[\Vert \hat p(t)\Vert_H^2\big]
+\mathbb E\int_t^T\Vert \hat q(s)\Vert_{\mathcal L_2^0}^2ds
+\mathbb E\int_t^T\int_{\R_0}\Vert \hat k(s,e)\Vert_H^2\nu(de)ds \\
&\leq
\mathbb E\big[\Vert \hat\xi(T)\Vert_H^2\big]
+2\mathbb E\Big[
\sup_{s\in[t,T]}\Vert \hat p(s)\Vert_H
\int_{(t,T]}\Vert \hat\zeta(s)\Vert_Hd|F|_v(s)
\Big]
+\mathbb E\int_{(t,T]}
\Vert \hat\zeta(s)\Vert_H^2\Delta F(s)dF(s)\\
&\hspace{1em}
+\mathbb E\int_t^T
\Bigg\{
2\varepsilon K_2\Vert \hat p(s)\Vert_V^2
+(1+\varepsilon)
\Big(
-\alpha\Vert \hat p(s)\Vert_V^2
+\lambda\Vert \hat p(s)\Vert_H^2
\Big)
+\frac{1}{1+\varepsilon}
\Vert \hat q(s)\Vert_{\mathcal L_2^0}^2
\\
&\hspace{5em}+\frac{4L_2}{{\varepsilon^2}}\Vert \hat p(s)\Vert_H^2
\Bigg\}ds
+\frac{{\varepsilon^2}\mu_1([-K,0])}{4}
\mathbb E\int_t^T
\mathbb E^{\mathcal F_s}
\Big[
\int_{-K}^0
\Big(
\Vert\hat p(s-r)\Vert_H^2
+\Vert\hat q(s-r)\Vert_{\mathcal L_2^0}^2\\
&\hspace{14em}
+\int_{\R_0}\Vert\hat k(s-r,e)\Vert_H^2\nu(de)
\Big)\mu_1(dr)
\Big]ds\\
&\hspace{1em}
+2\mathbb E\Bigg[
\sup_{s\in[t,T]}\Vert \hat p(s)\Vert_H
\int_t^T
\Big\Vert
\mathbb E^{\mathcal F_s}
\Big[
\int_{-K}^0
\Big(
g\big(s,p'(s-r),q'(s-r),k'(s-r,\cdot)\big)\\
&\hspace{13em}
-g'\big(s,p'(s-r),q'(s-r),k'(s-r,\cdot)\big)
\Big)\mu_1(dr)
\Big]
\Big\Vert_Hds
\Bigg] \\
&\leq
\mathbb E\Vert \hat\xi(T)\Vert_H^2
+2\mathbb E\Big[
\sup_{s\in[t,T]}\Vert \hat p(s)\Vert_H
\int_{(t,T]}\Vert \hat\zeta(s)\Vert_Hd|F|_v(s)
\Big]
+\mathbb E\int_{(t,T]}
\Vert \hat\zeta(s)\Vert_H^2\Delta F(s)dF(s)\\
&\hspace{1em}+C{\varepsilon^2}
\mathbb E\int_T^{T+K}
\Big(
\Vert \hat\xi(s)\Vert_H^2
+\Vert \hat\eta(s)\Vert_{\mathcal L_2^0}^2
+\int_{\R_0}\Vert \hat\rho(s,e)\Vert_H^2\nu(de)
\Big)ds\\
&\hspace{1em}
+\mathbb E\int_t^T
\Bigg\{
\big(2\varepsilon K_2-\alpha(1+\varepsilon)\big)
\Vert \hat p(s)\Vert_V^2
+\left(\tfrac{1}{1+\varepsilon}+C{\varepsilon^2}\right)
\Vert \hat q(s)\Vert_{\mathcal L_2^0}^2
\\
&\hspace{5em}+\left(\tfrac{4L_2}{{ \varepsilon^2}}
+\lambda(1+\varepsilon)
+C{\varepsilon^2}\right)
\Vert \hat p(s)\Vert_H^2+C{\varepsilon^2}
\int_{\R_0}\Vert \hat k(s,e)\Vert_H^2\nu(de)
\Bigg\}ds\\
&\quad
+2\mathbb E\Bigg[
\sup_{s\in[t,T]}\Vert \hat p(s)\Vert_H
\int_t^T
\Big\Vert
\mathbb E^{\mathcal F_s}
\Big[
\int_{-K}^0
\Big(
g\big(s,p'(s-r),q'(s-r),k'(s-r,\cdot)\big)\\
&\hspace{13em}
-g'\big(s,p'(s-r),q'(s-r),k'(s-r,\cdot)\big)
\Big)\mu_1(dr)
\Big]
\Big\Vert_Hds
\Bigg],
\end{align*}
where $C>0$ may depend on $\mu_1$ and may vary from line to line;
$\varepsilon$ will be chosen below.

Choosing $\varepsilon>0$ sufficiently small that
\[
2\varepsilon K_2-\alpha(1+\varepsilon)<0,\qquad
\frac{1}{1+\varepsilon}+C{\varepsilon^2}<1,
\qquad
C{\varepsilon^2}<1,
\]
we have
\begin{align*}
&\mathbb E\big[\Vert \hat p(t)\Vert_H^2\big]
+\mathbb E\int_t^T\Vert \hat q(s)\Vert_{\mathcal L_2^0}^2ds
+\mathbb E\int_t^T\Vert \hat p(s)\Vert_V^2ds
+\mathbb E\int_t^T\int_{\R_0}
\Vert \hat k(s,e)\Vert_H^2\nu(de)ds\\
&\leq
C\mathbb E\Bigg\{
\Vert \hat\xi(T)\Vert_H^2+\sup_{s\in[t,T]}\Vert \hat p(s)\Vert_H
\int_{(t,T]}\Vert \hat\zeta(s)\Vert_Hd|F|_v(s)
+\int_{(t,T]}\Vert \hat\zeta(s)\Vert_H^2\Delta F(s)dF(s)
\\
&\hspace{3em}+\int_t^T\Vert \hat p(s)\Vert_H^2ds
+\int_T^{T+K}
\Big(
\Vert \hat\xi(s)\Vert_H^2
+\Vert \hat\eta(s)\Vert_{\mathcal L_2^0}^2
+\int_{\R_0}\Vert \hat\rho(s,e)\Vert_H^2\nu(de)
\Big)ds\\
&\hspace{3em}
+\sup_{s\in[t,T]}\Vert \hat p(s)\Vert_H
\int_t^T
\Big\Vert
\mathbb E^{\mathcal F_s}
\Big[
\int_{-K}^0
\Big(
g\big(s,p'(s-r),q'(s-r),k'(s-r,\cdot)\big)\\
&\hspace{10em}
-g'\big(s,p'(s-r),q'(s-r),k'(s-r,\cdot)\big)
\Big)\mu_1(dr)
\Big]
\Big\Vert_Hds
\Bigg\},
\end{align*}
where $C$ is a positive constant depending on
$\lambda,\alpha,L_2,K_2$ and $\mu_1$.

Applying Gronwall's inequality to
$\mathbb E\big[\Vert \hat p(t)\Vert_H^2\big]$, we obtain, for any $a>0$,
\begin{align}\label{supout}
&\mathbb E\big[\Vert \hat p(t)\Vert_H^2\big]
+\mathbb E\int_t^T\Vert \hat q(s)\Vert_{\mathcal L_2^0}^2ds
+\mathbb E\int_t^T\Vert \hat p(s)\Vert_V^2ds
+\mathbb E\int_t^T\int_{\R_0}
\Vert \hat k(s,e)\Vert_H^2\nu(de)ds\notag\\
&\leq
C\mathbb E\Bigg\{
\Vert \hat\xi(T)\Vert_H^2+\sup_{s\in[t,T]}\Vert \hat p(s)\Vert_H
\int_{(t,T]}\Vert \hat\zeta(s)\Vert_Hd|F|_v(s)
+\int_{(t,T]}\Vert \hat\zeta(s)\Vert_H^2\Delta F(s)dF(s)\notag\\
&\hspace{3em}
+\int_T^{T+K}
\Big(
\Vert \hat\xi(s)\Vert_H^2
+\Vert \hat\eta(s)\Vert_{\mathcal L_2^0}^2
+\int_{\R_0}\Vert \hat\rho(s,e)\Vert_H^2\nu(de)
\Big)ds\notag\\
&\hspace{3em}
+\sup_{s\in[t,T]}\Vert \hat p(s)\Vert_H
\int_t^T
\Big\Vert
\mathbb E^{\mathcal F_s}
\Big[
\int_{-K}^0
\Big(
g\big(s,p'(s-r),q'(s-r),k'(s-r,\cdot)\big)\notag\\
&\hspace{13em}
-g'\big(s,p'(s-r),q'(s-r),k'(s-r,\cdot)\big)
\Big)\mu_1(dr)
\Big]
\Big\Vert_Hds
\Bigg\}\\
&\leq
C\mathbb E\Bigg\{
\Vert \hat\xi(T)\Vert_H^2+a\sup_{s\in[0,T]}\Vert \hat p(s)\Vert_H^2
+\int_{(0,T]}\Vert \hat\zeta(s)\Vert_H^2\Delta F(s)dF(s)
\notag\\
&\hspace{3em}
+\frac{1}{a}
\Big(
\int_{(0,T]}\Vert \hat\zeta(s)\Vert_Hd|F|_v(s)
\Big)^2+\int_T^{T+K}
\Big(
\Vert \hat\xi(s)\Vert_H^2
+\Vert \hat\eta(s)\Vert_{\mathcal L_2^0}^2
\notag\\
&\hspace{3em}
+\int_{\R_0}\Vert \hat\rho(s,e)\Vert_H^2\nu(de)
\Big)ds+\frac{1}{a}
\Big(
\int_0^T
\Big\Vert
\mathbb E^{\mathcal F_s}
\Big[
\int_{-K}^0
\Big(g\big(s,p'(s-r),q'(s-r),k'(s-r,\cdot)\big)\notag\\
&\hspace{10em}
-g'\big(s,p'(s-r),q'(s-r),k'(s-r,\cdot)\big)
\Big)\mu_1(dr)
\Big]
\Big\Vert_Hds
\Big)^2
\Bigg\}.\notag
\end{align}
Here $C$ is independent of $a$ and may vary from line to line.

For the Brownian integral, the Burkholder-Davis-Gundy
inequality gives, for some positive constant $D$,
\begin{align}\label{EQ-6}
	&\mathbb E\Big[
	\sup_{t\in[0,T]}
	\Big|
	\int_t^T
	\left\langle \hat q(s)dw(s),\hat p(s)\right\rangle_H
	\Big|
	\Big]\notag  \\
	&\leq
	D\mathbb E
	\Big(
	\int_0^T
	\Vert \hat q(s)\Vert_{\mathcal L_2^0}^2
	\Vert \hat p(s)\Vert_H^2ds
	\Big)^{1/2} \notag \\
	&\leq
	D\mathbb E\bigg[
	\sup_{s\in[0,T]}\Vert\hat p(s)\Vert_H
	\Big(
	\int_0^T
	\Vert \hat q(s)\Vert_{\mathcal L_2^0}^2ds
	\Big)^{1/2}
	\bigg] \\
	&\leq
	\frac18
	\mathbb E\Big[
	\sup_{s\in[0,T]}\Vert\hat p(s)\Vert_H^2
	\Big]
	+
	2D^2
	\mathbb E\int_0^T
	\Vert \hat q(s)\Vert_{\mathcal L_2^0}^2ds.\notag
\end{align}

For the compensated Poisson integral, the Burkholder-Davis-Gundy
inequality yields
	\begin{align}\label{EQ-6-jump}
	&\mathbb E\Big[
	\sup_{t\in[0,T]}
	\Big|
	\int_t^T\int_{\R_0}
	\left\langle\hat p(s-),\hat k(s,e)\right\rangle_H
	\tilde N(ds,de)
	\Big|
	\Big] \notag\\
	&\leq
	D\mathbb E
	\Big(
	\int_0^T\int_{\R_0}
	\Vert\hat p(s-)\Vert_H^2
	\Vert\hat k(s,e)\Vert_H^2
	N(ds,de)
	\Big)^{1/2} \notag\\
	&\leq
	D\mathbb E\bigg[
	\sup_{s\in[0,T]}\Vert\hat p(s)\Vert_H
	\Big(
	\int_0^T\int_{\R_0}
	\Vert\hat k(s,e)\Vert_H^2N(ds,de)
	\Big)^{1/2}
	\bigg] \\
	&\leq
	\frac18
	\mathbb E\Big[
	\sup_{s\in[0,T]}\Vert\hat p(s)\Vert_H^2
	\Big]
	+
	2D^2
	\mathbb E\int_0^T\int_{\R_0}
	\Vert\hat k(s,e)\Vert_H^2N(ds,de) \notag\\
	&=
	\frac18
	\mathbb E\Big[
	\sup_{s\in[0,T]}\Vert\hat p(s)\Vert_H^2
	\Big]
	+
	2D^2
	\mathbb E\int_0^T\int_{\R_0}
	\Vert\hat k(s,e)\Vert_H^2\nu(de)ds .\notag
	\end{align}
	
Fixing $\varepsilon>0$ as above, we take the supremum over
$t\in[0,T]$ on both sides of \eqref{EQ-5} and apply Young's
inequality to obtain
\begin{align*}
&\sup_{t\in[0,T]}\Vert\hat p(t)\Vert_H^2\leq
\frac14\sup_{t\in[0,T]}\Vert\hat p(t)\Vert_H^2
+C\Bigg\{
\Vert\hat\xi(T)\Vert_H^2
+
\Big(
\int_{(0,T]}
\Vert\hat\zeta(s)\Vert_Hd|F|_v(s)
\Big)^2
\\
&\hspace{3em}+\int_{(0,T]}
\Vert\hat\zeta(s)\Vert_H^2\Delta F(s)dF(s)
+\int_0^T
\Big(
\Vert\hat p(s)\Vert_H^2
+\Vert\hat q(s)\Vert_{\mathcal L_2^0}^2
+\Vert\hat p(s)\Vert_V^2
\Big)ds\\
&\hspace{3em}
+\int_0^T
\mathbb E^{\mathcal F_s}\Big[
\int_{-K}^0
\Big(
\Vert\hat p(s-r)\Vert_H^2
+\Vert\hat q(s-r)\Vert^2_{\mathcal L_2^0}
+\int_{\R_0}
\Vert\hat k(s-r,e)\Vert_H^2\nu(de)
\Big)\mu_1(dr)
\Big]ds\\
&\hspace{3em}
+
\bigg(
\int_0^T
\Big\Vert
\mathbb E^{\mathcal F_s}\Big[
\int_{-K}^0
\Big(
g\big(s,p'(s-r),q'(s-r),k'(s-r,\cdot)\big)\\
&\hspace{10em}
-g'\big(s,p'(s-r),q'(s-r),k'(s-r,\cdot)\big)
\Big)\mu_1(dr)
\Big]
\Big\Vert_Hds
\bigg)^2
\Bigg\}\\
&\quad
+2\sup_{t\in[0,T]}
\Big|
\int_t^T
\left\langle
\hat q(s)dw(s),\hat p(s)
\right\rangle_H
\Big|
+2\sup_{t\in[0,T]}
\Big|
\int_t^T\int_{\R_0}
\left\langle
\hat p(s-),\hat k(s,e)
\right\rangle_H
\tilde N(ds,de)
\Big|.
\end{align*}
For the anticipated terms, we use the following bound:
\begin{align*}
&\mathbb E\int_0^T
\mathbb E^{\mathcal F_s}\Big[
\int_{-K}^0
\Vert\hat q(s-r)\Vert_{\mathcal L_2^0}^2\mu_1(dr)
\Big]ds=
\int_{-K}^0
\mathbb E\int_{-r}^{T-r}
\Vert\hat q(s)\Vert_{\mathcal L_2^0}^2ds\mu_1(dr)\\
&\leq
\mu_1([-K,0])
\bigg\{
\mathbb E\int_0^T
\Vert\hat q(s)\Vert_{\mathcal L_2^0}^2ds
+
\mathbb E\int_T^{T+K}
\Vert\hat\eta(s)\Vert_{\mathcal L_2^0}^2ds
\bigg\},
\end{align*}
and the same estimates hold for the terms involving $\hat p$ and $\hat k$.
Taking the expectation of both sides of the supremum estimate and using
\eqref{EQ-6}, \eqref{EQ-6-jump}, and \eqref{supout}, we obtain, for some
$a>0$,
\begin{equation}\label{supin}
\begin{aligned}
&\mathbb E\Big[
\sup_{t\in[0,T]}\Vert\hat p(t)\Vert_H^2
\Big]\leq
\left({\frac34}+Ca\right)
\mathbb E\Big[
\sup_{t\in[0,T]}\Vert\hat p(t)\Vert_H^2
\Big] \\
&\quad
+C\mathbb E\Bigg\{
\Vert\hat\xi(T)\Vert_H^2 
+\int_T^{T+K}
\Big(
\Vert\hat\xi(s)\Vert_H^2
+\Vert\hat\eta(s)\Vert_{\mathcal L_2^0}^2
+\int_{\R_0}\Vert\hat\rho(s,e)\Vert_H^2\nu(de)
\Big)ds \\
&\hspace{3em}
+\int_{(0,T]}
\Vert\hat\zeta(s)\Vert_H^2\Delta F(s)dF(s) 
+\Big(1+\frac1a\Big)
\Big(
\int_{(0,T]}\Vert\hat\zeta(s)\Vert_Hd|F|_v(s)
\Big)^2 \\
&\hspace{3em}
+\left(1+\frac1a\right)
\bigg(
\int_0^T
\Big\Vert
\mathbb E^{\mathcal F_s}
\Big[
\int_{-K}^0
\Big(
g\big(s,p'(s-r),q'(s-r),k'(s-r,\cdot)\big)
\\
&\hspace{8em}
-g'\big(s,p'(s-r),q'(s-r),k'(s-r,\cdot)\big)
\Big)\mu_1(dr)
\Big]
\Big\Vert_Hds
\bigg)^2
\Bigg\}.
\end{aligned}
\end{equation}

Choosing $a$ sufficiently small that
${\frac34}+Ca<1$, we obtain
\begin{align}
&\mathbb E\Big[
\sup_{t\in[0,T]}\Vert\hat p(t)\Vert_H^2
\Big] \notag\\
&\leq
C\mathbb E\Bigg\{
\Vert\hat\xi(T)\Vert_H^2 
+\int_T^{T+K}
\Big(
\Vert\hat\xi(s)\Vert_H^2
+\Vert\hat\eta(s)\Vert_{\mathcal L_2^0}^2
+\int_{\R_0}\Vert\hat\rho(s,e)\Vert_H^2\nu(de)
\Big)ds \\
&\hspace{3em}
+\int_{(0,T]}
\Vert\hat\zeta(s)\Vert_H^2\Delta F(s)dF(s)
+\Big(
\int_{(0,T]}\Vert\hat\zeta(s)\Vert_Hd|F|_v(s)
\Big)^2 \notag\\
&\hspace{3em}
+\bigg(
\int_0^T
\Big\Vert
\mathbb E^{\mathcal F_s}
\Big[
\int_{-K}^0
\Big(
g\big(s,p'(s-r),q'(s-r),k'(s-r,\cdot)\big)
 \notag\\
&\hspace{8em}
-g'\big(s,p'(s-r),q'(s-r),k'(s-r,\cdot)\big)
\Big)\mu_1(dr)
\Big]
\Big\Vert_Hds
\bigg)^2
\Bigg\}. \notag
\end{align}
Combining this bound for the expected supremum with \eqref{supout}
gives \eqref{bes-difference}.
\end{proof}
We now use Theorem~\ref{es-p} to prove well-posedness of \eqref{absee-0}.

\begin{theorem}
	\label{ABSEE-thm} Assume (B1)--(B5). Then ABSEE~\eqref{absee-0} has a unique solution in $L_{\mathbb F}^2(0,T;V)\cap D_{\mathbb F}^2(0,T;H)
	\times L_{\mathbb F}^2(0,T;\mathcal L_2^0)
	\times L_{\nu,\mathbb F}^2(0,T;H)$. 
\end{theorem}
{
\begin{proof}
	Uniqueness follows directly from \eqref{bes-difference} in
	Theorem~\ref{es-p}. We prove existence in three steps.

	\textit{Step 1. The case $\zeta\equiv0$.}
	We use the continuation method. For any $\mu\in[0,1]$ and
	{$f_0\in L_{\mathbb F}^{2}(0,T;V^*)$}, consider the following ABSEE with
	jumps:
	\begin{equation}
	\label{absee2}
	\left\{
	\begin{aligned}
	-dp(t)=&\Big\{
	\mathcal M(t)p(t)+\mathcal N(t)q(t)
	+\mu\mathbb E^{\mathcal F_t}
	\Big[
	\int_{-K}^0
	g\big(t,p(t-r),q(t-r),k(t-r,\cdot)\big)\mu_1(dr)
	\Big]
	\\
	&\quad+f_0(t)
	\Big\}dt
	-q(t)dw(t)-\int_{\R_0}k(t,e)\tilde N(dt,de),
	\quad  t\in[0,T],\\
	p(t)=&\xi(t),\quad q(t)=\eta(t),\quad
	k(t,\cdot)=\rho(t,\cdot),\quad  t\in(T,T+K].
	\end{aligned}
	\right.
	\end{equation}
	The terminal condition is $p(T)=\xi(T)$. We show that \eqref{absee2} is well-posed for every $\mu\in[0,1]$. Then the
	desired result in the case $\zeta\equiv0$ follows by taking $\mu=1$ and
	$f_0\equiv0$.

 When $\mu=0$, equation \eqref{absee2} becomes a linear backward
stochastic evolution equation with jumps. By the standard
Galerkin approximation and energy estimates (see
\cite[Lemma 4.2]{OPZ2005} and \cite[Lemma 5.4]{mdst23}
for related arguments), it admits a unique solution
$(p,q,k)$ in
$
L_{\mathbb F}^2(0,T;V)\cap D_{\mathbb F}^2(0,T;H)
\times L_{\mathbb F}^2(0,T;\mathcal L_2^0)
\times L_{\nu,\mathbb F}^2(0,T;H).$

	
	Suppose that, for some fixed $\mu_0\in[0,1)$, equation \eqref{absee2}
	is well-posed for every {$f_0\in L_{\mathbb F}^{2}(0,T;V^*)$}.
	For any given
	$(P,Q,K)\in
	L_{\mathbb F}^2(0,T;V)\cap D_{\mathbb F}^2(0,T;H)
	\times L_{\mathbb F}^2(0,T;\mathcal L_2^0)
	\times L_{\nu, \mathbb F}^2(0,T;H),$
	with 
	$P(t)=\xi(t), Q(t)=\eta(t), K(t,\cdot)=\rho(t,\cdot),
	 t\in(T,T+K]$,
	consider the following equation for $\mu\in[0,1]$: 
	\begin{equation}
	\label{absee3}
	\left\{
	\begin{aligned}
	-dp(t)=&\bigg\{
	\mathcal M(t)p(t)+\mathcal N(t)q(t)
	+\mu_0\mathbb E^{\mathcal F_t}
	\Big[
	\int_{-K}^0
	g\big(t,p(t-r),q(t-r),k(t-r,\cdot)\big)\mu_1(dr)
	\Big]\\
	&
	+f_0(t)
	+(\mu-\mu_0)\mathbb E^{\mathcal F_t}
	\Big[
	\int_{-K}^0
	g\big(t,P(t-r),Q(t-r),K(t-r,\cdot)\big)\mu_1(dr)
	\Big]
	\bigg\}dt\\
	&
	-q(t)dw(t)-\int_{\R_0}k(t,e)\tilde N(dt,de),
	\quad  t\in[0,T],\\
	p(t)=&\xi(t),\quad q(t)=\eta(t),\quad
	k(t,\cdot)=\rho(t,\cdot),\quad  t\in(T,T+K].
	\end{aligned}
	\right.
	\end{equation}
	By the assumed well-posedness at $\mu_0$, equation \eqref{absee3} admits a
	unique solution $(p,q,k)$. This defines a mapping
$	I(P,Q,K)=(p,q,k).$
	Let $(P_i,Q_i,K_i)$, $i=1,2$, be two elements of the above space, and let
	$I(P_i,Q_i,K_i)=(p_i,q_i,k_i)$. Applying the estimate
	\eqref{bes-difference} to the two corresponding equations, we obtain
	\begin{align*}
	&\mathbb E\Big[\sup_{t\in[0,T]}\Vert p_1(t)-p_2(t)\Vert_H^2\Big]
	+\mathbb E\int_0^T\Vert p_1(t)-p_2(t)\Vert_V^2dt\\
	&\quad
	+\mathbb E\int_0^T\Vert q_1(t)-q_2(t)\Vert_{\mathcal L_2^0}^2dt
	+\mathbb E\int_0^T\int_{\R_0}
	\Vert k_1(t,e)-k_2(t,e)\Vert_H^2\nu(de)dt\\
	&\leq
	C|\mu-\mu_0|^2
	\mathbb E\int_0^T
	\Big(
	\Vert P_1(t)-P_2(t)\Vert_H^2
	+\Vert Q_1(t)-Q_2(t)\Vert_{\mathcal L_2^0}^2\\
	&\hspace{12em}
	+\int_{\R_0}\Vert K_1(t,e)-K_2(t,e)\Vert_H^2\nu(de)
	\Big)dt\\
	&\leq
	C|\mu-\mu_0|^2
	\bigg\{
	\mathbb E\int_0^T\Vert P_1(t)-P_2(t)\Vert_V^2dt
	+\mathbb E\int_0^T\Vert Q_1(t)-Q_2(t)\Vert_{\mathcal L_2^0}^2dt\\
	&\hspace{9em}
	+\mathbb E\int_0^T\int_{\R_0}
	\Vert K_1(t,e)-K_2(t,e)\Vert_H^2\nu(de)dt
	\bigg\},
	\end{align*}
	where $C$ is independent of $\mu$. Therefore, if
	$|\mu-\mu_0|<1/\sqrt{2C}$, the mapping $I$ is a contraction. Thus
	well-posedness extends from $\mu_0$ to a neighborhood of $\mu_0$.
	Starting from $\mu_0=0$ and repeating this argument finitely many times,
	we obtain existence and uniqueness for equation \eqref{absee2} for all
	$\mu\in[0,1]$.

	\textit{Step 2. The case where $\zeta$ takes values in $V$.}
	To remove the running terminal condition by translation, define
	\[
	\alpha(t)=\int_{(0,t]}\zeta(s)dF(s),\quad  t\in[0,T],
	\]
	and extend this process to $(T,T+K]$ by setting
	$\alpha(t)=0,$ for $t\in(T,T+K].$
	For $t\in[0,T]$, set
	\[
	\bar p(t)=p(t)+\alpha(t).
	\]
	On $(T,T+K]$, set
	\[
	\bar p(t)=\xi(t).
	\]
	Then $p(t)=\bar p(t)-\alpha(t)$ for $t\in[0,T+K]$, with the above
	convention for $\alpha$.
Since $\int_{(t,T]}\zeta(s)dF(s)=\alpha(T)-\alpha(t),$
	equation \eqref{absee-0} becomes
	\begin{equation}
	\label{translated-absee}
	\left\{
	\begin{aligned}
	\bar p(t)=&\xi(T)+\alpha(T)
	+\int_t^T\bigg\{
	\mathcal M(s)\bar p(s)-\mathcal M(s)\alpha(s)
	+\mathcal N(s)q(s)\\
	&\quad
	+\mathbb E^{\mathcal F_s}
	\Big[
	\int_{-K}^0
	g\big(s,\bar p(s-r)-\alpha(s-r),q(s-r),k(s-r,\cdot)\big)\mu_1(dr)
	\Big]
	\bigg\}ds\\
	&-\int_t^Tq(s)dw(s)
	-\int_t^T\int_{\R_0}k(s,e)\tilde N(ds,de),
	\quad  t\in[0,T],\\
	\bar p(t)=&\xi(t),\quad q(t)=\eta(t),\quad
	k(t,\cdot)=\rho(t,\cdot),\quad  t\in(T,T+K].
	\end{aligned}
	\right.
	\end{equation}
  The anticipated term 
$\mathbb E^{\mathcal F_s}\left[
\int_{-K}^0
g\big(s,\bar p(s-r)-\alpha(s-r),
q(s-r),k(s-r,\cdot)\big)\mu_1(dr)
\right]$
satisfies the same Lipschitz estimate with respect to
$(\bar p,q,k)$ as in Step 1, since $\alpha$ is fixed.
Moreover, its value at $(\bar p,q,k)=(0,0,0)$ belongs to
$L_{\mathbb F}^2(0,T;H)$ by (B1), (B4), (B5), and
$\zeta\in L_{\mathbb F,F}^2(0,T;V)$.
By (B3), we also have
$-\mathcal M(\cdot)\alpha(\cdot)
\in L_{\mathbb F}^2(0,T;V^*)$.
Therefore, the continuation argument in Step 1 can be
repeated to obtain a unique solution $(\bar p,q,k)$ 
to \eqref{translated-absee}. Consequently,
	\[
	p(t)=\bar p(t)-\alpha(t),\quad t\in[0,T],
	\]
	together with the same $q$ and $k$, gives a solution to
	\eqref{absee-0}. 
	\textit{Step 3. The case where $\zeta$ takes values in $H$.}
	Let $\zeta^n\in L_{\mathbb F,F}^2(0,T;V)$ be such that
	\[
	\mathbb E\int_{(0,T]}\Vert\zeta^n(t)-\zeta(t)\Vert_H^2d|F|_v(t)
	\longrightarrow0.
	\]
	For each $n\geq1$, consider the equation
	\begin{equation}
	\label{absee-01}
	\left\{
	\begin{aligned}
	p^n(t)=&\xi(T)+\int_{(t,T]}\zeta^n(s)dF(s)
	+\int_t^T\bigg\{
	\mathcal M(s)p^n(s)+\mathcal N(s)q^n(s)\\
	&\quad
	+\mathbb E^{\mathcal F_s}
	\Big[
	\int_{-K}^0
	g\big(s,p^n(s-r),q^n(s-r),k^n(s-r,\cdot)\big)\mu_1(dr)
	\Big]
	\bigg\}ds\\
	&-\int_t^Tq^n(s)dw(s)
	-\int_t^T\int_{\R_0}k^n(s,e)\tilde N(ds,de),
	\quad  t\in[0,T],\\
	p^n(t)=&\xi(t),\quad q^n(t)=\eta(t),\quad
	k^n(t,\cdot)=\rho(t,\cdot),\quad  t\in(T,T+K].
	\end{aligned}
	\right.
	\end{equation}
	By Step 2, \eqref{absee-01} admits a unique solution
	$(p^n,q^n,k^n)$.

	Applying \eqref{bes-difference} to $(p^n,q^n,k^n)$ and
	$(p^m,q^m,k^m)$, we obtain
	\begin{align*}
	&\mathbb E\Big[\sup_{t\in[0,T]}
	\Vert p^n(t)-p^m(t)\Vert_H^2\Big]
	+\mathbb E\int_0^T\Vert p^n(t)-p^m(t)\Vert_V^2dt\\
	&\quad
	+\mathbb E\int_0^T\Vert q^n(t)-q^m(t)\Vert_{\mathcal L_2^0}^2dt
	+\mathbb E\int_0^T\int_{\R_0}
	\Vert k^n(t,e)-k^m(t,e)\Vert_H^2\nu(de)dt\\
	&\leq
	C\bigg\{
	\mathbb E\int_{(0,T]}
	\Vert\zeta^n(t)-\zeta^m(t)\Vert_H^2\Delta F(t)dF(t)
	+\mathbb E
	\Big(
	\int_{(0,T]}
	\Vert\zeta^n(t)-\zeta^m(t)\Vert_Hd|F|_v(t)
	\Big)^2
	\bigg\}\\
	&\leq
	CK_F\mathbb E\int_{(0,T]}
	\Vert\zeta^n(t)-\zeta^m(t)\Vert_H^2d|F|_v(t).
	\end{align*}
	Thus $(p^n,q^n,k^n)$ is a Cauchy sequence in
	$L_{\mathbb F}^2(0,T;V)\cap D_{\mathbb F}^2(0,T;H)
	\times L_{\mathbb F}^2(0,T;\mathcal L_2^0)
	\times L_{\nu,\mathbb F}^2(0,T;H).$
Denote its limit by $(p,q,k)$.
It remains to pass to the limit in \eqref{absee-01}. For each
	$t\in[0,T]$, we have
	\[
	\mathbb E\Big\Vert
	\int_{(t,T]}(\zeta^n(s)-\zeta(s))dF(s)
	\Big\Vert_H^2
	\leq
	K_F\mathbb E\int_{(t,T]}
	\Vert\zeta^n(s)-\zeta(s)\Vert_H^2d|F|_v(s)
	\longrightarrow0.
	\]
	For the first drift term, (B3) gives
	\begin{align*}
	&\mathbb E\Big\Vert
	\int_t^T
	\big(\mathcal M(s)p^n(s)-\mathcal M(s)p(s)\big)ds
	\Big\Vert_{V^*}^2\leq
	TK_2^2\mathbb E\int_t^T
	\Vert p^n(s)-p(s)\Vert_V^2ds
	\longrightarrow0,
	\end{align*}
	and for the second drift term, \eqref{Myeq2-41(2)} gives
	\begin{align*}
	&\mathbb E\Big\Vert
	\int_t^T
	\big(\mathcal N(s)q^n(s)-\mathcal N(s)q(s)\big)ds
	\Big\Vert_{V^*}^2\leq
	C\mathbb E\int_t^T
	\Vert q^n(s)-q(s)\Vert_{\mathcal L_2^0}^2ds
	\longrightarrow0.
	\end{align*}
	The Lipschitz condition (B4), Jensen's inequality, and the finiteness of $\mu_1$ give
	\begin{align*}
	&\mathbb E\bigg\Vert
	\int_t^T
	\mathbb E^{\mathcal F_s}
	\left[
	\int_{-K}^0
	\Big(
	g\big(s,p^n(s-r),q^n(s-r),k^n(s-r,\cdot)\big)\right.\\
	&\hspace{8em}
	\left.
	-g\big(s,p(s-r),q(s-r),k(s-r,\cdot)\big)
	\Big)\mu_1(dr)
	\right]ds
	\bigg\Vert_H^2\\
	&\leq
	C\mathbb E\int_t^T
	\Big(
	\Vert p^n(s)-p(s)\Vert_H^2
	+\Vert q^n(s)-q(s)\Vert_{\mathcal L_2^0}^2
	+\int_{\R_0}\Vert k^n(s,e)-k(s,e)\Vert_H^2\nu(de)
	\Big)ds
	\longrightarrow0.
	\end{align*}
	Finally, the It\^o isometry and the isometry for compensated Poisson
	integrals give
	\[
	\mathbb E\Big\Vert
	\int_t^T(q^n(s)-q(s))dw(s)
	\Big\Vert_H^2
	=
	\mathbb E\int_t^T
	\Vert q^n(s)-q(s)\Vert_{\mathcal L_2^0}^2ds
	\longrightarrow0,
	\]
	and
	\[
	\mathbb E\Big\Vert
	\int_t^T\int_{\R_0}
	(k^n(s,e)-k(s,e))\tilde N(ds,de)
	\Big\Vert_H^2
	=
	\mathbb E\int_t^T\int_{\R_0}
	\Vert k^n(s,e)-k(s,e)\Vert_H^2\nu(de)ds
	\longrightarrow0.
	\]
	Thus $(p,q,k)$ satisfies \eqref{absee-0}.
\end{proof}
}
\begin{remark}\label{rem:absee-generator}
The conclusion of Theorem~\ref{ABSEE-thm} remains valid
when the anticipated generator is allowed to depend
explicitly on the delay parameter $r$. More precisely,
the anticipated term may take the form
\[
\mathbb E^{\mathcal F_s}\Big[
\int_{-K}^0
g\bigl(s,r,p(s-r),q(s-r),k(s-r,\cdot)\bigr)
\mu_1(dr)
\Big].
\]
This includes generators whose coefficients are
evaluated at the shifted time $s-r$.
Provided that the corresponding measurability and
integrability conditions hold and the Lipschitz
condition is satisfied uniformly in $r\in[-K,0]$,
the proof of Theorem~\ref{ABSEE-thm} applies
without modification.
\end{remark}
\section{Stochastic maximum principle}\label{section:smp}
In this section, we formulate an optimal control problem for stochastic delay
evolution equations driven by both a Wiener process and a compensated Poisson
random measure. We first derive a necessary maximum principle and then establish
a sufficient condition for optimality under suitable convexity assumptions.
\subsection{Problem formulation}
Let $U$ be a nonempty convex subset of a real separable Hilbert space $H_1$,
which is identified with its dual. Consider the controlled stochastic delay
evolution equation with jumps
\begin{equation}\label{state}
\left\{
\begin{aligned}
dx(t)&=\Big[A(t)x(t)+b\big(t,x_{\mu_1}(t),u_{\mu_2}(t)\big)\Big]dt\\&\hspace{1em}+\Big[B(t)x(t)+\sigma\big(t,x_{\mu_1}(t),u_{\mu_2}(t)\big)\Big]dw(t)\\&\hspace{1em}+\int_{\R_0}\theta\big(t,e,x_{\mu_1}(t-),{ u_{\mu_2}(t)}\big)\tilde N(dt,de), \quad t\in[0,T],\\
x(t)&=\gamma(t),u(t)=v_0(t),\quad t\in[-K,0].
\end{aligned}
\right.
\end{equation}
Here $\mu_1$ and $\mu_2$ are finite  measures on $[-K,0]$, and
\[
	x_{\mu_1}(t):=\int_{-K}^0x(t+s)\mu_1(ds),
	\qquad
	u_{\mu_2}(t):=\int_{-K}^0u(t+s)\mu_2(ds).
\]
The cost functional is
\begin{align*}
J(u(\cdot))=\E\bigg[\int_0^Tf\big(t,x_{\mu_1}(t),u_{\mu_2}(t)\big)dt+\Phi\big(x_{\mu_1}(T)\big)\bigg].
\end{align*}
Here $
	A:[0,T]\times \Omega \rightarrow \mathcal{L}(V,V^{\ast })$ and
	$B:[0,T]\times \Omega \rightarrow \mathcal{L}(V,\mathcal{L}_{2}^{0})$ are random unbounded linear operators,
and $
	b:[0,T]\times \Omega \times H\times H_1\rightarrow H$,  $\sigma :[0,T]\times
	\Omega \times H\times H_1\rightarrow \mathcal{L}_{2}^{0}$,  $\theta:[0,T]\times \Omega\times \R_0 \times H\times H_1\rightarrow H$
are nonlinear coefficients. The control process $u(\cdot)$ takes values in $U$. The functions $\gamma(\cdot )\in  C(-K,0;H)$, $
v_0(\cdot )\in L^{2}(-K,0;U)$ are given initial paths. The cost coefficients are $\Phi:\Omega \times H\rightarrow \mathbb{R}\text{ and } f:[0,T]\times \Omega\times
	H \times
	H_{1}\rightarrow \mathbb{R}$.

The admissible control set $\mathcal U$ is defined by
\begin{align*}
\mathcal U:=&
\Big\{
u:[-K,T]\times\Omega\to U:\ 
u \text{ is } \mathcal P/\mathcal B(H_1)\text{-measurable on }[0,T]\times\Omega,
\ u\in L_{\mathbb F}^2(0,T;H_1),
\\&\hspace{2em} \text{ with } u(t)=v_0(t),\ t\in[-K,0]
\Big\}.
\end{align*}
We impose the following conditions.
\begin{itemize} 
	\item[({H1})] $b(\cdot ,\cdot ,0,0)\in L_{\mathbb{F}}^{2}(0,T;H)$, $%
	\sigma (\cdot ,\cdot ,0,0)\in L_{\mathbb{F}}^{2}(0,T;\mathcal{L}_{2}^{0}),  \theta (\cdot ,\cdot,\cdot ,0,0)\in L^{2}_{\nu,\mathbb F}(0,T;H)$.
	
	\item[({H2})] The operators $A$ and $B$ satisfy the coercivity and boundedness conditions (A2)-(A3).
	{\item[({H3})]
For each $(x,u)\in H\times H_1$, the functions
$b(\cdot,\cdot,x,u)$ and $\sigma(\cdot,\cdot,x,u)$ are progressively
measurable, and $\theta(\cdot,\cdot,\cdot,x,u)$ is
$\mathcal P\otimes\mathcal B(\R_0)/\mathcal B(H)$-measurable.
For almost all $(t,\omega)\in[0,T]\times\Omega$,
$b(t,\omega,\cdot,\cdot)$ and $\sigma(t,\omega,\cdot,\cdot)$ are
continuously Fr\'echet differentiable, while
$\theta(t,\omega,e,\cdot,\cdot)$ is  Fr\'echet
differentiable for $\nu$-almost all $e\in\R_0$ with its derivatives
continuous in $(x,u)$ under the corresponding
$L_\nu^2$ operator norms.
Moreover, there exists a constant $C>0$ such that
\begin{align*}
&\|\partial_x b(t,x,u)\|_{\mathcal L(H)}
+\|\partial_u b(t,x,u)\|_{\mathcal L(H_1,H)}
+\|\partial_x\sigma(t,x,u)\|_{\mathcal L(H,\mathcal L_2^0)}
+\|\partial_u\sigma(t,x,u)\|_{\mathcal L(H_1,\mathcal L_2^0)}
\\
&\quad
+\left(
\int_{\R_0}
\Big[
\|\partial_x\theta(t,e,x,u)\|_{\mathcal L(H)}^2
+\|\partial_u\theta(t,e,x,u)\|_{\mathcal L(H_1,H)}^2
\Big]\nu(de)
\right)^{1/2}
\leq C
\end{align*}
for almost all $(t,\omega)\in[0,T]\times\Omega$ and all
$(x,u)\in H\times H_1$.}
\item[({H4})]
For each $(x,u)\in H\times H_1$,
$f(\cdot,\cdot,x,u)$ is progressively measurable,
and for each $x\in H$, $\Phi(\cdot,x)$ is
$\mathcal F_T$-measurable.
Moreover,
$f(\cdot,\cdot,0,0)\in L_{\mathbb F}^2(0,T;\mathbb R),
\Phi(\cdot,0)\in L^2(\Omega;\mathbb R).$
The functions $f$ and $\Phi$ are continuously
Fr\'echet differentiable with respect to $(x,u)$
and $x$, respectively, with uniformly bounded
derivatives.
	\end{itemize}
Under (H1)--(H4), the derivative bounds in (H3) imply the Lipschitz condition
(A4). Hence, by Theorem~\ref{exu}, \eqref{state} admits a unique solution
$	x^u(\cdot)\in
	L_{\mathbb F}^2(0,T;V)\cap D_{\mathbb F}^2(-K,T;H)$
for every
$u(\cdot)\in\mathcal U$.
\subsection{Variational equation}
Let $\bar u(\cdot)\in \mathcal{U}$ be an optimal control, and let $\bar
x(\cdot)$ be the corresponding solution to \eqref{state}.  For $\rho \in \lbrack 0,1]$ and 
$u(\cdot )\in \mathcal{U}$, we define the perturbation 
of $\bar u(\cdot)$ by
\begin{equation*}
	u^{\rho }(\cdot )=\bar{u}(\cdot )+\rho (u(\cdot )-\bar{u}(\cdot )).
\end{equation*}
By the convexity of $U$, we have $u^{\rho }(\cdot )\in \mathcal{U}$. Let $x^{\rho}(\cdot )$ be the solution of \eqref{state} corresponding to $u^{\rho }(\cdot )$.

For $b(t,x,u), \sigma(t,x,u), \theta(t,e,x,u), f(t,x,u)$ and $\Phi(x)$, with $(x,u)\in H\times
H_{1},$ we use the following notation for $\varphi=b, \sigma, f$ and $\tau=x,u$:
\begin{align}\label{e:abbreviations}
	\begin{aligned}
		\varphi (t)& :=\varphi (t,\bar x_{\mu_1}(t),\bar u_{\mu_2}(t)), \quad\quad\quad\quad
		\partial _{\tau }\varphi (t):=\partial _{\tau }\varphi (t,\bar x_{\mu_1}(t),\bar u_{\mu_2}(t)), \\
        \theta (t,e)& :=\theta (t,e,\bar x_{\mu_1}(t-),\bar u_{\mu_2}(t)), \quad
		\partial _{\tau }\theta (t,e):=\partial _{\tau }\theta(t,e,\bar x_{\mu_1}(t-),\bar u_{\mu_2}(t)), \\
		\Phi(T)& :=\Phi(\bar{x}_{\mu_1}(T)), \quad\quad\quad\quad\quad\quad\quad
		\partial _{x}\Phi(T):=\partial _{x}\Phi(\bar{x}_{\mu_1}(T)).
	\end{aligned}
\end{align}

The variational equation along the optimal pair $(\bar{x}(\cdot ),\bar{u}(\cdot ))$ for \eqref{state} is
\begin{equation}  \label{e-hat-x}
	\left\{ \begin{aligned} d\hat{x}(t)=&
		\Big[A(t)\hat{x}(t)+\partial_xb(t)\hat x_{\mu_1}(t)+\partial_{u
		} b(t)\big(u_{\mu_2}(t)-\bar{u}_{\mu_2}(t)\big)\Big]dt \\ &
		+\Big[B(t)\hat{x}(t)+\partial_x\sigma(t)\hat x_{\mu_1}(t)+\partial_u \sigma(t)\big(u_{\mu_2}(t)-\bar{u}_{\mu_2}(t)\big)\Big]dw(t)\\ &
+\int_{\R_0}\big[\partial_x\theta(t,e)\hat x_{\mu_1}(t-)+\partial_u \theta(t,e)\big(u_{\mu_2}(t)-\bar{u}_{\mu_2}(t)\big)\big ]\tilde N(dt,de),\quad t\in \lbrack 0,T], \\ \hat{x}(t)=& 0,\quad t\in
		\lbrack -K ,0].\end{aligned}\right.
\end{equation}
By Theorem \ref{exu}, 
equation \eqref{e-hat-x}
has a unique solution
$\hat x(\cdot)\in
L_{\mathbb F}^2(0,T;V)\cap D_{\mathbb F}^2(-K,T;H)$.

The following two lemmas establish estimates for
the state variation and characterize the first-order
variation of the cost functional. 
\begin{lemma}
	\label{Myle4-1} Assume {(H1)}--{(H4)}. Then, as $\rho\to 0$, 
	\begin{align*}
		& \mathbb{E}\Big[ \sup\limits_{t\in[0,T]}\Vert x^{\rho }(t)-\bar{x}%
		(t)\Vert _{H}^{2}\Big] +\mathbb{E}\int_{0}^{T}\Vert x^{\rho }(t)-\bar{x}%
		(t)\Vert _{V}^{2}dt=O(\rho ^{2}); \\
		& \mathbb{E}\Big[ \sup\limits_{t\in[0,T]}\Vert x^{\rho }(t)-\bar{x}%
		(t)-\rho \hat{x}(t)\Vert _{H}^{2}\Big] +\mathbb{E}\int_0^T\Vert x^{\rho }(t)-%
		\bar{x}(t)-\rho \hat{x}(t)\Vert _{V}^{2}dt=o(\rho ^{2}).
	\end{align*}
\end{lemma}The proof is omitted; see \cite[Lemma 5.1]{LSW25} for a similar argument.
\begin{lemma}\label{variational inequality}
Under assumptions {(H1)}--{(H4)}, we have
\begin{align}\label{ve}
&\lim_{\rho\to 0} \frac{J(u^{\rho}(\cdot))-J(\bar u(\cdot))}{\rho}\\&=\E\int_0^T\Big\{\big<\partial_xf(t),\hat x_{\mu_1}(t)\big>_H+\big<\partial_uf(t),u_{\mu_2}(t)-\bar u_{\mu_2}(t)\big>_{H_1}\Big\}dt+\E\Big[\big<\partial_x\Phi(T),\hat x_{\mu_1}(T)\big>_H\Big]\notag.
\end{align}
\end{lemma}
\begin{proof}Note that
{\small\begin{align*}
&J(u^{\rho}(\cdot))-J(\bar u(\cdot))\\&=\E\bigg[\int_0^T\big\{f(t,x^{\rho}_{\mu_1}(t),u^{\rho}_{\mu_2}(t))-f(t)\big\}dt\bigg]+\E\Big[\Phi(x_{\mu_1}^{\rho}(T))-\Phi(\bar x_{\mu_1}(T))\Big]\\&=\E\int_0^T\Big<\int_0^1\partial_xf\Big(t,\bar x_{\mu_1}(t)+\lambda\big(x^{\rho}_{\mu_1}(t)-\bar x_{\mu_1}(t)\big),\bar u_{\mu_2}(t)+\lambda\big(u^{\rho}_{\mu_2}(t)-\bar u_{\mu_2}(t)\big)\Big)d\lambda,x^{\rho}_{\mu_1}(t)-\bar x_{\mu_1}(t)\Big>_Hdt\\&\hspace{0.2em}+\E\int_0^T\Big<\int_0^1\partial_uf\Big(t,\bar x_{\mu_1}(t)+\lambda\big(x^{\rho}_{\mu_1}(t)-\bar x_{\mu_1}(t)\big),\bar u_{\mu_2}(t)+\lambda\big(u^{\rho}_{\mu_2}(t)-\bar u_{\mu_2}(t)\big)\Big)d\lambda,u^{\rho}_{\mu_2}(t)-\bar u_{\mu_2}(t)\Big>_{H_1}dt\\&\hspace{0.2em}+\E\Big[\Big<\int_0^1\partial_x\Phi\Big(\bar x_{\mu_1}(T)+\lambda(x_{\mu_1}^{\rho}(T)-\bar x_{\mu_1}(T))\Big)d\lambda,x_{\mu_1}^{\rho}(T)-\bar x_{\mu_1}(T)\Big>_H\Big].
\end{align*}
Using Lemma~\ref{Myle4-1}, the continuity and boundedness of
$\partial_x f$, $\partial_u f$ and $\partial_x\Phi$, we apply
the dominated convergence theorem to obtain
\begin{align*}
&\lim_{\rho\to 0}
\frac{J(u^\rho(\cdot))-J(\bar u(\cdot))}{\rho}\\
&=
\E\int_0^T
\Big\{
\big\langle\partial_xf(t),\hat x_{\mu_1}(t)\big\rangle_H
+\big\langle\partial_uf(t),
u_{\mu_2}(t)-\bar u_{\mu_2}(t)\big\rangle_{H_1}
\Big\}dt
+\E\Big[
\big\langle\partial_x\Phi(T),\hat x_{\mu_1}(T)\big\rangle_H
\Big].
\end{align*}}
The proof is complete.
\end{proof}
\subsection{Stochastic maximum principle}
Let $\big(p(\cdot),q(\cdot),k(\cdot,\cdot)\big)$ solve the following adjoint equation:
\begin{equation}\label{e-adjoint}
\left\{\begin{aligned}
p(t)&={\int_{I_t}\E^{\mathcal F_s}\big[\partial_x \Phi(T)\big]\mu_1(d(s-T))}+\int_t^T\bigg\{A^*(s)p(s)+B^*(s)q(s)\\&\hspace{1em}+\E^{\mathcal F_s}\Big[\int_{-K}^0\Big\{(\partial_xb)^*(s-r)p(s-r)+(\partial_x\sigma)^*(s-r)q(s-r)\\&\hspace{1em}+\int_{\R_0}(\partial _x\theta)^*(s-r,e)k(s-r,e) \nu(de)+\partial_x f(s-r)\Big\}\mu_1(dr)\Big]\bigg\}ds\\&\hspace{1em}-\int_{t}^T q(s)dw(s)-\int_t^T\int_{\R_0}k(s,e)\tilde N(ds,de),\\
p(t)&=0,\ \ q(t)=0\ \ ,k(t,\cdot)=0\ \ ,\quad t\in(T,T+K],
\end{aligned}\right.
\end{equation}
where {$I_t=(t,T]\cap [T-K,T]$} for $t\in [0,T]$. In \eqref{e-adjoint}, the coefficients
$\partial_xb(t)$, $\partial_x\sigma(t)$, $\partial_x\theta(t,e)$ and
$\partial_xf(t)$ are understood to be zero for $t\in(T,T+K]$.  Under (H1)--(H4),  it follows from Theorem~\ref{ABSEE-thm} (see also Remark~\ref{rem:absee-generator})
 that equation \eqref{e-adjoint} admits a unique solution
\[
(p(\cdot),q(\cdot),k(\cdot,\cdot))
\in
L_{\mathbb F}^2(0,T;V)\cap D_{\mathbb F}^2(0,T;H)
\times L_{\mathbb F}^2(0,T;\mathcal L_2^0)
\times L_{\nu,\mathbb F}^2(0,T;H).
\]

Define the \emph{Hamiltonian} $H:[0,T] \times\Omega\times    H\times H_1
\times H\times \mathcal{L}_{2}^{0}\times L_{\nu}^2(\R_0;H)\longrightarrow \mathbb R$ by
\begin{equation}
	\begin{aligned} H(t,\omega,x,u,p,q,k):=&\left\langle b(t,x,u),p\right\rangle _{H}+\big< \sigma (t,x,u),q\big>_{\mathcal{L}_{2}^{0}}\\&+\int_{\R_0}\big<\theta(t,e,x,u),k(e)\big>_H\nu(de)
		 +f(t,x,u).\end{aligned}
	\label{Hamiltionian}
\end{equation}
Set
\[
\begin{aligned}
H(t):=&
\big\langle b(t,\bar x_{\mu_1}(t),\bar u_{\mu_2}(t)),p(t)\big\rangle_H
+\big\langle \sigma(t,\bar x_{\mu_1}(t),\bar u_{\mu_2}(t)),q(t)\big\rangle_{\mathcal L_2^0}\\
&+\int_{\R_0}
\big\langle
\theta(t,e,\bar x_{\mu_1}(t-),\bar u_{\mu_2}(t)),k(t,e)
\big\rangle_H\nu(de)
+f(t,\bar x_{\mu_1}(t),\bar u_{\mu_2}(t)).
\end{aligned}
\]
For $\tau=x,u$, we denote by $\partial_\tau H(t)$ the corresponding derivative
of the Hamiltonian along the optimal state-control pair, where the terms
involving $b$, $\sigma$, and $f$ are evaluated at
$\big(\bar x_{\mu_1}(t),\bar u_{\mu_2}(t)\big)$, while the term involving
$\theta$ is evaluated at
$\big(\bar x_{\mu_1}(t-),\bar u_{\mu_2}(t)\big)$. 
{The coefficients
$\partial_u b(t)$, $\partial_u\sigma(t)$,
$\partial_u\theta(t,e)$, and $\partial_u f(t)$
are also understood to be zero for $t\in(T,T+K]$.} 

By the definition of $H$ in \eqref{Hamiltionian}, equation \eqref{e-adjoint} becomes
\begin{equation}\label{e-adjoint-H}
\left\{
\begin{aligned}
p(t)
&=
\int_{I_t}
\E^{\mathcal F_s}\big[\partial_x\Phi(T)\big]\,
\mu_1(d(s-T))\\
&\quad
+\int_t^T
\bigg\{
A^*(s)p(s)+B^*(s)q(s)
+\E^{\mathcal F_s}
\Big[
\int_{-K}^0
\partial_x H(s-r)\,\mu_1(dr)
\Big]
\bigg\}ds\\
&\quad
-\int_t^T q(s)\,dw(s)
-\int_t^T\int_{\R_0}
k(s,e)\,\widetilde N(ds,de),
\quad  t\in[0,T],\\
p(t)&=0,\ \  q(t)=0,\ \ k(t,\cdot)=0,
\quad t\in(T,T+K].
\end{aligned}
\right.
\end{equation}

\begin{theorem}
	\label{SMP} Suppose that (H1)--(H4) hold. Let $\bar{u}(\cdot )$ be an optimal
	control, and let $\bar{x}(\cdot )$ be the corresponding solution to \eqref{state}. Let $(p(\cdot ),q(\cdot ),k(\cdot,\cdot))$ be the solution
	of \eqref{e-adjoint}. Then 
	\begin{equation}
		\Big<\mathbb{E}^{\mathcal{F}_{t}}\Big[\int_{-K
		}^{0}\partial_uH(t-r)\mu_2(dr)\Big],u-\bar{u}(t)\Big>_{H_{1}}\geq 0,
		\label{ne}
	\end{equation}
	holds for all $u\in U$ and almost all $(t,\omega)\in[0,T]%
	\times \Omega$.
\end{theorem}

{\begin{lemma}\label{delay-duality-formula}
Let $E$ and $F$ be separable Hilbert spaces, and let $\mu$ be a
finite measure on $[-K,0]$. Let
\[
\Lambda:[0,T]\times\Omega\longrightarrow\mathcal L(E,F)
\]
be weakly measurable, in the sense that, for every $x\in E$ and
$y\in F$, the real-valued process
$(t,\omega)\longmapsto
\big\langle \Lambda(t,\omega)x,y\big\rangle_F$
is progressively measurable. Assume that there exists a constant
$L>0$ such that
$\|\Lambda(t,\omega)\|_{\mathcal L(E,F)}
\leq L$
for almost all $(t,\omega)\in[0,T]\times\Omega$. Extend $\Lambda$ to $(T,T+K]$ by setting
$\Lambda(t)=0,$ $ t\in(T,T+K].$
Given  processes $\eta \in L_{%
\mathbb{F}}^{2}(-K ,T;E)$ satisfying $\eta (t)=0$ for $t\in \lbrack -K ,0)$ and $g\in L_{\mathbb{F}}^{2}(0,T+K ;F)$
satisfying $g(t)=0$ for $t\in (T,T+K ]$, we have
\begin{align}
&\mathbb E\int_0^T
\Big<
\Lambda(t)\eta_\mu(t),g(t)
\Big>_Fdt
=
\mathbb E\int_0^T
\Big<
\eta(t),
\mathbb E^{\mathcal F_t}
\Big[
\int_{-K}^0
\Lambda(t-r)^*g(t-r)\mu(dr)
\Big]
\Big>_Edt.
\label{eq:delay-duality}
\end{align}
where 
$\eta_\mu(t)
=
\int_{-K}^0\eta(t+r)\mu(dr)$
for $t\in[0,T]$.
\end{lemma}

\begin{proof}
We omit $\omega$ from the notation.
We first verify that all the terms appearing in
\eqref{eq:delay-duality} are well defined. For every fixed $y\in F$,
the $E$-valued process
$(t,\omega)\longmapsto \Lambda(t,\omega)^*y$
is weakly measurable. Indeed, for every $x\in E$,
\[
\big\langle \Lambda(t,\omega)^*y,x\big\rangle_E
=
\big\langle y,\Lambda(t,\omega)x\big\rangle_F,
\]
and the right-hand side is measurable by the assumption on
$\Lambda$. Since $E$ is separable, Pettis' measurability theorem implies
that
$(t,\omega)\longmapsto \Lambda(t,\omega)^*y$
is strongly measurable.

Now let $g$ be an $F$-valued measurable process. Approximating $g$ by
simple $F$-valued measurable processes and using
$\|\Lambda(t,\omega)^*y\|_E
\leq L\|y\|_F,$
we obtain that
$(t,\omega)\longmapsto
\Lambda(t,\omega)^*g(t,\omega)$
is strongly measurable. Approximating the delayed process by simple functions also shows that 
$(t,r,\omega)\longmapsto
\Lambda(t,\omega)\eta(t+r,\omega)$
is jointly measurable.

To prove \eqref{eq:delay-duality}, we apply Fubini's theorem to obtain
\begin{align*}
&\mathbb E\int_0^T
\big\langle
\Lambda(t)\eta_\mu(t),g(t)
\big\rangle_Fdt =
\mathbb E\int_0^T\int_{-K}^0
\big\langle
\Lambda(t)\eta(t+r),g(t)
\big\rangle_F
\mu(dr)dt \\
&=
\mathbb E\int_{-K}^0\int_0^T
\big\langle
\eta(t+r),\Lambda(t)^*g(t)
\big\rangle_E
dt\mu(dr)\\
&=
\mathbb E\int_{-K}^0\int_r^{T+r}
\big\langle
\eta(t),\Lambda(t-r)^*g(t-r)
\big\rangle_E
dt\mu(dr)\\
&=
\mathbb E\int_{-K}^0\int_0^T
\big\langle
\eta(t),\Lambda(t-r)^*g(t-r)
\big\rangle_E
dt\mu(dr),
\end{align*}
where the last equality follows from $\eta(t)=0$ for $t\in [-K,0)$ and $g(t-r)=0$ for $t>T+r$.

Applying Fubini's theorem once more, we obtain
\begin{align*}
&\mathbb E\int_{-K}^0\int_0^T
\big\langle
\eta(t),\Lambda(t-r)^*g(t-r)
\big\rangle_E
dt\mu(dr)\\
&=
\mathbb E\int_0^T
\Big\langle
\eta(t),
\int_{-K}^0
\Lambda(t-r)^*g(t-r)\mu(dr)
\Big\rangle_Edt\\
&=
\mathbb E\int_0^T
\Big\langle
\eta(t),
\mathbb E^{\mathcal F_t}
\Big[
\int_{-K}^0
\Lambda(t-r)^*g(t-r)\mu(dr)
\Big]
\Big\rangle_Edt.
\end{align*}
Therefore,
\begin{align*}
&\mathbb E\int_0^T
\big\langle
\Lambda(t)\eta_\mu(t),g(t)
\big\rangle_Fdt=
\mathbb E\int_0^T
\Big\langle
\eta(t),
\mathbb E^{\mathcal F_t}
\Big[
\int_{-K}^0
\Lambda(t-r)^*g(t-r)\mu(dr)
\Big]
\Big\rangle_Edt,
\end{align*}
which proves the desired identity.
\end{proof}}
\begin{proof}[Proof of Theorem \ref{SMP}]
Applying It\^o's formula with jumps to
$\langle p(t),\hat x(t)\rangle_H$ on $[0,T]$, we obtain
\begin{align}\label{ito}
&\langle p(T),\hat x(T)\rangle_H
-\langle p(0),\hat x(0)\rangle_H\notag\\
&=
-\int_{T-K}^T
\Big\langle
\E^{\mathcal F_t}\big[\partial_x\Phi(T)\big],
\hat x(t)
\Big\rangle_H
\mu_1(d(t-T))\notag\\
&\quad
-\int_0^T
\Big\langle
\E^{\mathcal F_t}
\Big[
\int_{-K}^0
\Big\{
(\partial_xb)^*(t-r)p(t-r)
+(\partial_x\sigma)^*(t-r)q(t-r)\notag\\
&\hspace{6em}
+\int_{\R_0}
(\partial_x\theta)^*(t-r,e)k(t-r,e)\nu(de)
+\partial_xf(t-r)
\Big\}\mu_1(dr)
\Big],
\hat x(t)
\Big\rangle_Hdt\notag\\
&\quad
+\int_0^T
\bigg\{
-\big\langle A^*(t)p(t),\hat x(t)\big\rangle_*
-\big\langle B^*(t)q(t),\hat x(t)\big\rangle_*\notag\\
&\hspace{4em}
+\big\langle
p(t),
A(t)\hat x(t)\big\rangle_*
+\Big\langle
p(t),
\partial_xb(t)\hat x_{\mu_1}(t)
+\partial_ub(t)
\big(u_{\mu_2}(t)-\bar u_{\mu_2}(t)\big)
\Big\rangle_H\\
&\hspace{4em}
+\big\langle
q(t),
B(t)\hat x(t)\big\rangle_{\mathcal L_2^0}
+\Big\langle
q(t),
\partial_x\sigma(t)\hat x_{\mu_1}(t)
+\partial_u\sigma(t)
\big(u_{\mu_2}(t)-\bar u_{\mu_2}(t)\big)
\Big\rangle_{\mathcal L_2^0}
\bigg\}dt\notag\\
&\quad
+\int_0^T\int_{\R_0}
\Big\langle
k(t,e),
\partial_x\theta(t,e)\hat x_{\mu_1}(t-)
+\partial_u\theta(t,e)
\big(u_{\mu_2}(t)-\bar u_{\mu_2}(t)\big)
\Big\rangle_H
N(dt,de)\notag\\
&\quad
+\int_0^T
\big\langle
\hat x(t),q(t)dw(t)
\big\rangle_H
+\int_0^T\int_{\R_0}
\big\langle
\hat x(t-),k(t,e)
\big\rangle_H
\widetilde N(dt,de)\notag\\
&\quad
+\int_0^T
\Big\langle
p(t),
\Big[
B(t)\hat x(t)
+\partial_x\sigma(t)\hat x_{\mu_1}(t)
+\partial_u\sigma(t)
\big(u_{\mu_2}(t)-\bar u_{\mu_2}(t)\big)
\Big]dw(t)
\Big\rangle_H\notag\\
&\quad
+\int_0^T\int_{\R_0}
\Big\langle
p(t-),
\partial_x\theta(t,e)\hat x_{\mu_1}(t-)
+\partial_u\theta(t,e)
\big(u_{\mu_2}(t)-\bar u_{\mu_2}(t)\big)
\Big\rangle_H
\widetilde N(dt,de).\notag
\end{align}
{Taking expectations and applying Lemma \ref{delay-duality-formula}, we obtain
\begin{align}\label{duality of partialH}
&\E\int_0^T
\bigg\{
\big\langle
\partial_xb(t)\hat x_{\mu_1}(t),
p(t)
\big\rangle_H
+
\big\langle
\partial_x\sigma(t)\hat x_{\mu_1}(t),
q(t)
\big\rangle_{\mathcal L_2^0}
\notag\\
&\hspace{4em}
+
\int_{\R_0}
\big\langle
\partial_x\theta(t,e)\hat x_{\mu_1}(t),
k(t,e)
\big\rangle_H\nu(de)
+
\big\langle
\partial_xf(t),
\hat x_{\mu_1}(t)
\big\rangle_H
\bigg\}dt
\notag\\
&=
\E\int_0^T
\Big\langle
\hat x(t),
\E^{\mathcal F_t}
\Big[
\int_{-K}^0
\Big\{
(\partial_xb)^*(t-r)p(t-r)
+
(\partial_x\sigma)^*(t-r)q(t-r)
\\
&\hspace{8em}
+
\int_{\R_0}
(\partial_x\theta)^*(t-r,e)k(t-r,e)\nu(de)
+
\partial_xf(t-r)
\Big\}\mu_1(dr)
\Big]
\Big\rangle_Hdt.
\notag
\end{align}
Moreover, since $\hat x(t)$ is $\mathcal F_t$-measurable and
$\hat x(t)=0$ for $t\in[-K,0)$,
\begin{align}\label{eq:Phi}
&\E\int_{T-K}^T
\Big\langle
\E^{\mathcal F_t}\big[\partial_x\Phi(T)\big],
\hat x(t)
\Big\rangle_H
\mu_1(d(t-T))\notag\\
&=
\E\int_{-K}^0
\Big\langle
\partial_x\Phi(T),\hat x(T+r)
\Big\rangle_H\mu_1(dr)=
\E\Big\langle
\partial_x\Phi(T),\hat x_{\mu_1}(T)
\Big\rangle_H.
\end{align}
Using \eqref{ito}, \eqref{eq:Phi}, \eqref{duality of partialH} and the definitions of the adjoint operators, we cancel the terms
involving $\partial_xb$, $\partial_x\sigma$, and
$\partial_x\theta$ and obtain
\begin{align}\label{eq:state-control-duality}
&\E\Big\langle
\partial_x\Phi(T),
\hat x_{\mu_1}(T)
\Big\rangle_H
+
\E\int_0^T
\big\langle
\partial_xf(t),
\hat x_{\mu_1}(t)
\big\rangle_Hdt
\notag\\
&=
\E\int_0^T
\bigg\{
\Big\langle
\partial_ub(t)
\big(u_{\mu_2}(t)-\bar u_{\mu_2}(t)\big),
p(t)
\Big\rangle_H
+
\Big\langle
\partial_u\sigma(t)
\big(u_{\mu_2}(t)-\bar u_{\mu_2}(t)\big),
q(t)
\Big\rangle_{\mathcal L_2^0}
\\
&\hspace{4em}
+
\int_{\R_0}
\Big\langle
\partial_u\theta(t,e)
\big(u_{\mu_2}(t)-\bar u_{\mu_2}(t)\big),
k(t,e)
\Big\rangle_H\nu(de)
\bigg\}dt.\notag
\end{align}

By Lemma \ref{variational inequality},
\begin{align*}
&\lim_{\rho\to0}
\frac{J(u^\rho(\cdot))-J(\bar u(\cdot))}{\rho}\\
&=
\E\Big\langle
\partial_x\Phi(T),
\hat x_{\mu_1}(T)
\Big\rangle_H
+
\E\int_0^T
\bigg\{
\big\langle
\partial_xf(t),
\hat x_{\mu_1}(t)
\big\rangle_H
+
\Big\langle
\partial_uf(t),
u_{\mu_2}(t)-\bar u_{\mu_2}(t)
\Big\rangle_{H_1}
\bigg\}dt.
\end{align*}
Combining this identity with \eqref{eq:state-control-duality}, we obtain
\begin{align*}
&\lim_{\rho\to0}
\frac{J(u^\rho(\cdot))-J(\bar u(\cdot))}{\rho}\\
&=
\E\int_0^T
\bigg\{
\Big\langle
\partial_ub(t)
\big(u_{\mu_2}(t)-\bar u_{\mu_2}(t)\big),
p(t)
\Big\rangle_H
+
\Big\langle
\partial_u\sigma(t)
\big(u_{\mu_2}(t)-\bar u_{\mu_2}(t)\big),
q(t)
\Big\rangle_{\mathcal L_2^0}
\notag\\
&\hspace{4em}
+
\int_{\R_0}
\Big\langle
\partial_u\theta(t,e)
\big(u_{\mu_2}(t)-\bar u_{\mu_2}(t)\big),
k(t,e)
\Big\rangle_H\nu(de)
+
\Big\langle
\partial_uf(t),
u_{\mu_2}(t)-\bar u_{\mu_2}(t)
\Big\rangle_{H_1}
\bigg\}dt.
\end{align*}

Applying Lemma \ref{delay-duality-formula} to the control-derivative terms gives
\begin{align*}
&\lim_{\rho\to0}
\frac{J(u^\rho(\cdot))-J(\bar u(\cdot))}{\rho}\\
&=
\E\int_0^T
\Big\langle
u(t)-\bar u(t),
\E^{\mathcal F_t}
\Big[
\int_{-K}^0
\Big\{
(\partial_ub)^*(t-r)p(t-r)
+
(\partial_u\sigma)^*(t-r)q(t-r)
\notag\\
&\hspace{8em}
+
\int_{\R_0}
(\partial_u\theta)^*(t-r,e)k(t-r,e)\nu(de)
+
\partial_uf(t-r)
\Big\}\mu_2(dr)
\Big]
\Big\rangle_{H_1}dt\\
&=
\E\int_0^T
\Big\langle
\E^{\mathcal F_t}
\Big[
\int_{-K}^0
\partial_uH(t-r)\mu_2(dr)
\Big],
u(t)-\bar u(t)
\Big\rangle_{H_1}dt.
\end{align*}
By the optimality of $\bar u(\cdot)$, we have
$
\lim_{\rho\to0}
\frac{J(u^\rho(\cdot))-J(\bar u(\cdot))}{\rho}
\geq0.$
Therefore,
\begin{align*}
\E\int_0^T
\Big\langle
\E^{\mathcal F_t}
\Big[
\int_{-K}^0
\partial_uH(t-r)\mu_2(dr)
\Big],
u(t)-\bar u(t)
\Big\rangle_{H_1}dt
\geq0.
\end{align*}
Since $u(\cdot)\in\mathcal U$ is arbitrary, localization of the control
perturbation yields
\begin{align*}
\Big\langle
\E^{\mathcal F_t}
\Big[
\int_{-K}^0
\partial_uH(t-r)\mu_2(dr)
\Big],
v-\bar u(t)
\Big\rangle_{H_1}
\geq0,
\quad  v\in U,
\end{align*}
for almost all $(t,\omega)$, which is precisely
\eqref{ne}.}
\end{proof}

\subsection{Sufficient maximum principle}

 In this subsection, we establish the sufficiency of the necessary condition \eqref{ne} under suitable convexity assumptions.

\begin{theorem}\label{sufficient}
Suppose that {(H1)}--{(H4)} hold. Let $\bar u(\cdot)\in\mathcal U$, let
$\bar x(\cdot)$ be the corresponding solution of \eqref{state}, and let
$(p(\cdot),q(\cdot),k(\cdot,\cdot))$ be the solution of \eqref{e-adjoint}
associated with $(\bar x(\cdot),\bar u(\cdot))$. Assume that
\begin{enumerate}
	\item[(a)] $\Phi(\omega,\cdot)$ is convex for almost every $\omega$;
	\item[(b)] for $dt\times dP$-almost all $(t,\omega)$, $H\big(t,\omega,x,u,p(t),q(t),k(t,\cdot)\big)$
is convex on $H\times H_1$ in the sense that for all
	$(x,u),(x',u')\in H\times H_1$,
	\begin{align*}
	&H\big(t,\omega,x,u,p(t),q(t),k(t,\cdot)\big)
	-H\big(t,\omega,x',u',p(t),q(t),k(t,\cdot)\big)\\
	&\quad\geq
	\big\langle
	\partial_xH\big(t,\omega,x',u',p(t),q(t),k(t,\cdot)\big),x-x'
	\big\rangle_H\\
	&\qquad\quad+
	\big\langle
	\partial_uH\big(t,\omega,x',u',p(t),q(t),k(t,\cdot)\big),u-u'
	\big\rangle_{H_1};
	\end{align*}
	\item[(c)] outside a single $dt\times dP$-null set, the variational
	inequality \eqref{ne} holds simultaneously for every $v\in U$. 
\end{enumerate}
Then $\bar u(\cdot)$ is an optimal control.
\end{theorem}

\begin{proof}
Fix any $u(\cdot)\in\mathcal U$, and let $x^u(\cdot)$ be the
corresponding solution to \eqref{state}. Set
\[
\hat x(t):=x^u(t)-\bar x(t),\quad  t\in[-K,T],
\]
and define
\begin{align*}
\hat b(t)
&:=
b\bigl(t,x_{\mu_1}^u(t),u_{\mu_2}(t)\bigr)
-b\bigl(t,\bar x_{\mu_1}(t),\bar u_{\mu_2}(t)\bigr),\\
\hat\sigma(t)
&:=
\sigma\bigl(t,x_{\mu_1}^u(t),u_{\mu_2}(t)\bigr)
-\sigma\bigl(t,\bar x_{\mu_1}(t),\bar u_{\mu_2}(t)\bigr),\\
\hat\theta(t,e)
&:=
\theta\bigl(t,e,x_{\mu_1}^u(t-),u_{\mu_2}(t)\bigr)
-\theta\bigl(t,e,\bar x_{\mu_1}(t-),\bar u_{\mu_2}(t)\bigr).
\end{align*}
Since $x^u(t)=\bar x(t)=\gamma(t)$ for $t\in[-K,0]$, we have
$\hat x(t)=0$ on $[-K,0]$.

Applying It\^o's formula to
$\langle p(t),\hat x(t)\rangle_H$ on $[0,T]$ and taking expectations,
we obtain
\begin{align}
&\mathbb E\int_{T-K}^{T}
\Big\langle
\mathbb E^{\mathcal F_t}\big[\partial_x\Phi(T)\big],
\hat x(t)
\Big\rangle_H
\mu_1(d(t-T))
\nonumber\\
&\quad
+\mathbb E\int_0^T
\Big\langle
\mathbb E^{\mathcal F_t}
\Big[
\int_{-K}^0
\partial_xH(t-r)\mu_1(dr)
\Big],
\hat x(t)
\Big\rangle_Hdt
\nonumber\\
&=
\mathbb E\int_0^T
\left\{
\langle\hat b(t),p(t)\rangle_H
+\langle\hat\sigma(t),q(t)\rangle_{\mathcal L_2^0}
+\int_{\R_0}
\langle\hat\theta(t,e),k(t,e)\rangle_H\nu(de)
\right\}dt.
\label{ito-s}
\end{align}
Next, we apply Lemma \ref{delay-duality-formula} to obtain
\begin{align}\label{eq:H-s}
&\E\int_0^T
\Big\langle
\E^{\mathcal F_t}
\Big[
\int_{-K}^0
\partial_xH(t-r)\mu_1(dr)
\Big],
\hat x(t)
\Big\rangle_Hdt=
\E\int_0^T
\big\langle
\partial_xH(t),\hat x_{\mu_1}(t)
\big\rangle_Hdt.
\end{align}
Combining \eqref{ito-s} and \eqref{eq:H-s} with \eqref{eq:Phi} gives
\begin{align}\label{duality-s}
&\E\Big\langle
\partial_x\Phi(T),\hat x_{\mu_1}(T)
\Big\rangle_H
+
\E\int_0^T
\big\langle
\partial_xH(t),\hat x_{\mu_1}(t)
\big\rangle_Hdt\notag\\
&=
\E\int_0^T
\bigg\{
\big\langle \hat b(t),p(t)\big\rangle_H
+
\big\langle \hat\sigma(t),q(t)\big\rangle_{\mathcal L_2^0}
+
\int_{\R_0}
\big\langle \hat\theta(t,e),k(t,e)\big\rangle_H
\nu(de)
\bigg\}dt.
\end{align}
By the definition of the Hamiltonian, 
\begin{align*}
&J(u(\cdot))-J(\bar u(\cdot))
\\&=
\E\Big[
\Phi\big(x^u_{\mu_1}(T)\big)
-\Phi\big(\bar x_{\mu_1}(T)\big)
\Big]+
\E\int_0^T\Big[
f\big(t,x^u_{\mu_1}(t),u_{\mu_2}(t)\big)
-f\big(t,\bar x_{\mu_1}(t),\bar u_{\mu_2}(t)\big)
\Big]dt\\&=\E\Big[
\Phi\big(x^u_{\mu_1}(T)\big)
-\Phi\big(\bar x_{\mu_1}(T)\big)
\Big]+\E\int_0^T\bigg\{H\big(t,x^u_{\mu_1}(t),u_{\mu_2}(t),p(t),q(t),k(t,\cdot)\big)
\\
&\qquad\quad-H\big(t,\bar x_{\mu_1}(t),\bar u_{\mu_2}(t),
p(t),q(t),k(t,\cdot)\big)
-\big\langle\hat b(t),p(t)\big\rangle_H
-\big\langle\hat\sigma(t),q(t)\big\rangle_{\mathcal L_2^0}
\\
&\qquad\quad-\int_{\R_0}
\big\langle\hat\theta(t,e),k(t,e)\big\rangle_H\nu(de)\bigg\}dt.
\end{align*}
By the convexity of $\Phi$
and of the Hamiltonian $H$ with respect to the state and control
variables, we obtain
\begin{align*}
&J(u(\cdot))-J(\bar u(\cdot))
\\&\geq
\E\Big\langle
\partial_x\Phi(T),\hat x_{\mu_1}(T)
\Big\rangle_H+
\E\int_0^T
\bigg\{
\big\langle
\partial_xH(t),\hat x_{\mu_1}(t)
\big\rangle_H
+
\big\langle
\partial_uH(t),
u_{\mu_2}(t)-\bar u_{\mu_2}(t)
\big\rangle_{H_1}\\
&\hspace{5em}
-\big\langle\hat b(t),p(t)\big\rangle_H
-\big\langle\hat\sigma(t),q(t)\big\rangle_{\mathcal L_2^0}
-\int_{\R_0}
\big\langle\hat\theta(t,e),k(t,e)\big\rangle_H\nu(de)
\bigg\}dt\\&
=
\E\int_0^T
\Big\langle
\partial_uH(t),
u_{\mu_2}(t)-\bar u_{\mu_2}(t)
\Big\rangle_{H_1}dt,
\end{align*}
where the last equality follows from \eqref{duality-s}.
Applying the delay-duality identity to the control term gives
\begin{align*}
&\E\int_0^T
\Big\langle
\partial_uH(t),
u_{\mu_2}(t)-\bar u_{\mu_2}(t)
\Big\rangle_{H_1}dt=
\E\int_0^T
\Big\langle
\E^{\mathcal F_t}
\Big[
\int_{-K}^0
\partial_uH(t-r)\mu_2(dr)
\Big],
u(t)-\bar u(t)
\Big\rangle_{H_1}dt.
\end{align*}
Therefore, by \eqref{ne},
$J(u(\cdot))-J(\bar u(\cdot))\geq0.$
Since $u(\cdot)\in\mathcal U$ is arbitrary, $\bar u(\cdot)$ is an
optimal control.

\end{proof}

 \section{Spatial resource management with delayed harvesting}
\label{sec:app}

We apply the maximum principle to a spatial resource-management
problem with state and control delays.

\subsection{The controlled spatial model}

Let $\mathcal O\subset\mathbb R^d$ be a bounded Lipschitz
domain and set
\[
V=H_0^1(\mathcal O),\quad
H=L^2(\mathcal O),\quad
V^*=H^{-1}(\mathcal O),
\]
with
$\|z\|_V=\|\nabla z\|_{L^2(\mathcal O;\mathbb R^d)}$. Let $H_1=\mathbb R^m$ and $U=\prod_{j=1}^m[0,\overline u_j],
$
where $\overline u_j>0$ is the maximum permitted
harvesting rate in zone $j$. We denote by $\mathcal U$ the set of admissible controls
defined in Section~4.1.

 Fix $0<K<T$. On this Gelfand triple $(V,H,V^*)$, we consider the following controlled
stochastic reaction--diffusion equation:
\begin{equation*}\label{app:state}
\left\{
\begin{aligned}
 dx(t)=&\Big[\kappa\Delta x(t)-a_0x(t)+a_1x_{\mu_1}(t)
                  -\sum_{j=1}^m d_j u_{\mu_2,j}(t)\Big]dt\\
 &+\Big[\sigma_0+\sigma_1x_{\mu_1}(t)
                  +\sum_{j=1}^m s_j u_{\mu_2,j}(t)\Big]dw(t)\\
 &+\int_{\mathbb R_0}\Big[\eta_0(e)+\eta_1(e)x_{\mu_1}(t-)
                  +\sum_{j=1}^m\ell_j(e)u_{\mu_2,j}(t)\Big]
       \widetilde N(dt,de),\quad t\in[0,T],\\
 x(t)=&\gamma(t),\quad t\in[-K,0].
\end{aligned}
\right.
\end{equation*}
Here $\Delta:V\to V^*$ denotes the Dirichlet Laplacian
with homogeneous boundary conditions.
The state $x(t)\in H$ represents the spatial distribution
of a renewable resource, such as forest resources or fish
stocks. For simplicity, we do not impose a nonnegativity
constraint on the state. In applications, $x$ may
instead represent deviations from a reference
resource level. The control $u(t)=(u_1(t),\ldots,u_m(t))$ specifies
the planned harvesting rates in $m$ management zones.
Here $\mu_1$ and $\mu_2$ are probability measures on $[-K,0]$, and
$x_{\mu_1}(t)$ and $u_{\mu_2}(t)$ represent the delayed resource state
and harvesting rate, respectively.  $\gamma\in C(-K,0;H)$ is the given
initial state history.

Let $\kappa>0$, $a_0\geq0$, $a_1,\sigma_1\in\mathbb R$, and
$d_j,s_j,\sigma_0\in H$, where $d_j\geq0$ a.e. on $\mathcal O$.
We take $\mathcal K=\mathbb R$, so that $w$ is one-dimensional.
For the jump coefficients, assume
$\eta_0\in L_\nu^2(\mathbb R_0;H), \eta_1\in L_\nu^2(\mathbb R_0;\mathbb R)$ and  $\ell_j\in L_\nu^2(\mathbb R_0;H)$,
for $1\leq j\leq m$.
All coefficients are deterministic.
The drift describes spatial diffusion, resource loss, and harvesting,
while the Brownian and Poisson terms represent continuous
fluctuations and sudden disturbances, respectively.

The objective is to minimize
\begin{equation*}\label{app:cost}
J(u)=\mathbb E\Big[
\int_0^T f(u_{\mu_2}(t))\,dt
+\Phi(x_{\mu_1}(T))
\Big],
\end{equation*}
over $\mathcal U$, where
\[
f(v)=\sum_{j=1}^m
\left[c_j\big(\sqrt{1+v_j^2}-1\big)-\pi_jv_j\right],\quad \Phi(z)=\lambda_T\left(
\sqrt{1+\langle z,\mathbf 1_{\mathcal O}\rangle_H^2}
-\langle z,\mathbf 1_{\mathcal O}\rangle_H
\right),
\]
with $c_j>0$, $\pi_j\geq0$, and $\lambda_T>0$.
Here $f$ represents harvesting costs minus revenue,
while $\Phi$ penalizes low remaining resource levels.
Both $f$ and $\Phi$ are convex and continuously
Fr\'echet differentiable, with
\begin{equation}\label{app:grad}
\begin{aligned}
\partial_{v_j}f(v)
&=\frac{c_jv_j}{\sqrt{1+v_j^2}}-\pi_j,\quad
\partial_x\Phi(z)
&=\lambda_T\Big(
\frac{\langle z,\mathbf 1_{\mathcal O}\rangle_H}
{\sqrt{1+\langle z,\mathbf 1_{\mathcal O}\rangle_H^2}}
-1\Big)\mathbf 1_{\mathcal O}.
\end{aligned}
\end{equation}
Their derivatives are globally bounded, and $f$ is
strictly convex on $\mathbb R^m$.

To verify (H1)--(H4), take $A=\kappa\Delta-a_0I_H$
and $B=0$ in \eqref{state}. For every $z\in V$,
\[
2\langle Az,z\rangle_*
=-2\kappa\|z\|_V^2-2a_0\|z\|_H^2,
\qquad
\|Az\|_{V^*}\leq C\|z\|_V,
\]
where the second estimate follows from Poincar\'e's
inequality. Thus, (H2) holds. The remaining assumptions follow directly from the
conditions on the coefficients and the bounded derivatives
of $f$ and $\Phi$.

\subsection{The adjoint equation and optimal harvesting}

Let $\bar u(\cdot)\in\mathcal U$ and let $\bar x(\cdot)$ be the
corresponding state. By \eqref{app:grad}, the terminal
datum is given by
\[
\zeta(t)=\lambda_T\mathbb E^{\mathcal F_t}
\Big[
\frac{\langle\bar x_{\mu_1}(T),
\mathbf 1_{\mathcal O}\rangle_H}
{\sqrt{1+\langle\bar x_{\mu_1}(T),
\mathbf 1_{\mathcal O}\rangle_H^2}}
-1
\Big]\mathbf 1_{\mathcal O},
\qquad 0\leq t\leq T.
\]
The process $\zeta$ is a c\`adl\`ag martingale satisfying
$\|\zeta(t)\|_H
\leq 2\lambda_T|\mathcal O|^{1/2},
0\leq t\leq T.$

The associated adjoint equation is
\begin{equation*}\label{app:adj}
\left\{
\begin{aligned}
p(t)=&
\int_{I_t}\zeta(s)\mu_1(d(s-T))
+\int_t^T\bigg\{
\kappa\Delta p(s)-a_0p(s)+\mathbb E^{\mathcal F_s}\Big[
\int_{-K}^0
\Big(
a_1p(s-r)\\
&\quad+\sigma_1q(s-r)
+\int_{\mathbb R_0}\eta_1(e)k(s-r,e)\nu(de)
\Big)\mu_1(dr)
\Big]
\bigg\}ds\\
&-\int_t^Tq(s)dw(s)
-\int_t^T\int_{\mathbb R_0}
k(s,e)\widetilde N(ds,de),
\quad t\in[0,T],\\
p(t)=&0,\ q(t)=0,\ k(t,\cdot)=0,
\quad t\in(T,T+K],
\end{aligned}
\right.
\end{equation*}
where $I_t=(t,T]\cap[T-K,T]$.
By Theorem~\ref{ABSEE-thm}, the adjoint equation admits a
unique solution $(p(\cdot),q(\cdot),k(\cdot))$.
The corresponding Hamiltonian is given by
\[
\begin{aligned}
H(t,x,u,p,q,k)
=&\Big<a_1x-\sum_{j=1}^m d_ju_j,p\Big>_H+\Big<
\sigma_0+\sigma_1x+\sum_{j=1}^m s_ju_j,q
\Big>_H\\
&+\int_{\mathbb R_0}
\Big<
\eta_0(e)+\eta_1(e)x+\sum_{j=1}^m\ell_j(e)u_j,
k(e)
\Big>_H\nu(de)
+f(u).
\end{aligned}
\]
Since the Hamiltonian is convex in $(x,u)$ and $\Phi$
is convex, Theorems~\ref{SMP} and~\ref{sufficient}
imply that $\bar u(\cdot)$ is optimal if and only if the following inequality holds
for each $j=1,\ldots,m$,
\begin{equation}\label{app:vi}
\begin{aligned}
&\mathbb E^{\mathcal F_t}\bigg[
\int_{[-K,0]\cap[t-T,0]}
\bigg(
-\langle d_j,p(t-r)\rangle_H
+\langle s_j,q(t-r)\rangle_H
+\int_{\mathbb R_0}
\langle\ell_j(e),k(t-r,e)\rangle_H\nu(de)
\\
&\qquad\qquad+\frac{c_j\bar u_{\mu_2,j}(t-r)}
{\sqrt{1+\bar u_{\mu_2,j}(t-r)^2}}
-\pi_j
\bigg)\mu_2(dr)
\bigg](v_j-\bar u_j(t))\geq0,
\end{aligned}
\end{equation}
for every $v_j\in[0,\overline u_j]$ and
almost all $(t,\omega)$.

\end{document}